\documentclass[ijoc,sglanonrev]{informs4}

\usepackage{eqndefns-left}
\RequirePackage{tgtermes}
\RequirePackage{newtxtext}
\RequirePackage{newtxmath}
\RequirePackage{bm}
\RequirePackage{endnotes}

\OneAndAHalfSpacedXII %

\usepackage{algorithm}
\usepackage{algpseudocode}
\usepackage{tikz}
\usetikzlibrary{arrows.meta,backgrounds,calc,fit,positioning,shapes.geometric}

\usepackage{pgfplots}
\usepackage{pgfplotstable}
\pgfplotsset{compat=1.17}
\usepgfplotslibrary{groupplots}

\usepackage{multirow}
\usepackage{booktabs}
\usepackage{array}
\usepackage{makecell}
\usepackage{tabularx}
\usepackage{threeparttable}
\usepackage{siunitx}
\usepackage[export]{adjustbox}
\usepackage{pdflscape}
\usepackage{rotating}
\usepackage[dvipsnames]{xcolor}
\usepackage{float}
\usepackage{placeins}
\usepackage{longtable}

\usepackage{amsmath}     %
\allowdisplaybreaks

\makeatletter
\newenvironment{breakalign}{\start@align\@ne\st@rredfalse\m@ne}{\math@cr\black@\totwidth@\egroup$$\ignorespacesafterend}
\makeatother

\newcommand{\eqlab}[3][c]{\makebox[0.12\linewidth][l]{#2}\makebox[0.62\linewidth][#1]{$\displaystyle #3$}}

\newenvironment{breakablealgorithm}[1]{%
  \par\medskip\noindent\rule{\linewidth}{0.8pt}\par\nobreak\vspace{1pt}%
  \refstepcounter{algorithm}%
  \noindent\textbf{Algorithm~\thealgorithm}\ #1\par\nobreak\vspace{-3pt}%
  \noindent\rule{\linewidth}{0.4pt}\par\nobreak
  \begingroup\footnotesize}%
  {\par\endgroup\vspace{-6pt}\noindent\rule{\linewidth}{0.4pt}\par\medskip}

\usepackage{natbib}
 \bibpunct[, ]{(}{)}{,}{a}{}{,}%
 \def\bibfont{\small}%

\EquationsNumberedThrough    %

\TheoremsNumberedThrough     %
\ECRepeatTheorems  %

\MANUSCRIPTNO{IJOC-0001-2026.00}

\usepackage[colorlinks=true, linkcolor=blue, citecolor=blue, urlcolor=blue]{hyperref}

\makeatletter
\def\theARTICLETOP{\vspace*{-40pt}}
\RRHSecondLine{}\LRHSecondLine{}
\def\theARTICLEABSTRACT{%
  \HOOKb
  \vspace*{18pt}
  \begin{minipage}[t]{\textwidth}\parindent1em
    \ABSfont
    \noindent\theABSTRACT\endgraf
    \vskip5pt
    \theFUNDING
    \theKEYWORDS
  \noindent  \hrulefill
  \end{minipage}%
  \vspace*{0pt}}
\makeatother

\begin{document}

\makeatletter
\g@addto@macro\normalsize{%
  \setlength\abovedisplayskip{6pt}\setlength\belowdisplayskip{6pt}%
  \setlength\abovedisplayshortskip{3pt}\setlength\belowdisplayshortskip{3pt}}
\makeatother
\normalsize

\setlength{\intextsep}{6pt plus 1pt minus 1pt}     %
\setlength{\textfloatsep}{8pt plus 1pt minus 2pt}  %
\setlength{\floatsep}{6pt plus 1pt minus 1pt}      %

\flushbottom

\RUNAUTHOR{Shchichko et al.}
\RUNTITLE{\texttt{L2Ofor2SP}: Learning-to-Optimize for Two-stage Stochastic Programs with Continuous Recourse}

\TITLE{\texttt{L2Ofor2SP}: Learning-to-Optimize for Two-stage Stochastic Programs with Continuous Recourse}

\ARTICLEAUTHORS{%
\AUTHOR{Lidiia Shchichko}
\AFF{Concordia University, CIRRELT, GERAD, COSMO, and IVADO, Montr\'{e}al, Canada, \EMAIL{l\_shchic@live.concordia.ca}}
\AUTHOR{Satyaveer S. Chauhan}
\AFF{Concordia University and CIRRELT, Montr\'{e}al, Canada}
\AUTHOR{Erick Delage}
\AFF{GERAD \& Department of Decision Sciences, HEC Montr\'{e}al, Montr\'{e}al, Canada; Mila, Montr\'{e}al, Canada}
\AUTHOR{Roussos Dimitrakopoulos}
\AFF{McGill University, COSMO, GERAD, and IVADO, Montr\'{e}al, Canada}
} %

\ABSTRACT{%
We propose a learning framework for families of two-stage stochastic programs (2SP) with binary first-stage decisions and continuous recourse. Rather than fitting the recourse value at sampled decisions, a graph neural network predicts either a score for each first-stage variable or a (possibly infeasible) solution. The framework then obtains a decision by optimizing a surrogate objective with these scores over the original first-stage feasible set (score-based policy) or by projecting the solution onto that set (direct policy); for binary variables, both reduce to a linear objective over the original first-stage variables and constraints. The policies are trained with an objective-based loss, which requires no labels, or with an imitation-based loss. Each 2SP instance is represented using a bipartite graph whose size does not depend on the number of scenarios. On stochastic capacitated facility-location and mine-planning instances with up to 25 times more first-stage variables and 50 times more scenarios than in training, both versions in general outperform the best variant of Benders decomposition, the expected-value problem, and an amortized extension of Neur2SP, a state of the art machine learning method. In particular, the score-based policy trained with the objective-based loss is 1005 (facility location) and 123 (mine planning) times faster than Benders decomposition; its decisions are within 0.2\% of it on facility location, against 3.4\% for the expected-value solution, and have the smallest average shortfall on mine planning: 8.1\%, against 14.5\% for the expected-value solution and 22.6\% for Neur2SP, which are also 166 and 52 times slower, respectively.
}%

\FUNDING{This research was supported by IVADO.}


\maketitle

\section{Introduction}\label{sec:Intro}

In two-stage stochastic programming (2SP), decision variables are partitioned into two categories. The first-stage decisions must be made before the uncertain parameters are known. Once uncertainty is realized and the random outcomes are observed, additional adaptive actions can be taken by selecting the second-stage (recourse) variables. The goal is, thus, to determine the first-stage decisions that minimize the total expected cost - comprising the initial costs and the expected value of the second-stage (recourse) costs.

Focusing on binary first-stage and continuous recourse, we write a two-stage linear stochastic program in a standard form as:
\begin{subequations}\label{eq:2SP}
\setlength{\abovedisplayskip}{2pt}\setlength{\belowdisplayskip}{2pt}%
\begin{align}
\eqlab[l]{\smash{\raisebox{-0.9\baselineskip}{(2SP)}}}{\hspace{2.5em}\min_{x \in \{0, 1\}^{n_x}} \left\{ c^{\top}x + \mathbb{E}_{\xi \sim \mathbb{P}} \left[ Q(x, \xi) \right] : Ax \leq b \right\}}
\label{eq:twostage_obj}\\
\eqlab[l]{}{\hspace{2.5em}\text{with} \quad Q(x, \xi) := \inf_{y \in \mathbb{R}^{n_y}} \left\{ q^{\top} y : T x + W y \leq h \right\}}
\label{eq:second_stage}
\end{align}
\end{subequations}
where $\xi := (q, T, W, h)$ denotes the parameters of the second-stage problem: some (or all) of them are uncertain within a domain $\Xi$. The \emph{value function} $Q:\mathbb R^{n_x}\times\Xi\to\mathbb R\cup\{\pm\infty\}$ returns the cost of optimal second-stage (recourse) decisions $y \in \mathbb{R}^{n_y}$ under the realization of $\xi$, given the first-stage decisions $x$, where $n_x$ and $n_y$ are the numbers of first-stage and second-stage variables.  Such 2SPs, with binary first stage and continuous recourse, are widely used in stochastic programming \citep{birge2011introduction}.

Since the expectation in (\ref{eq:twostage_obj}) is generally intractable, it is approximated with sample average approximation (SAA): given $S$ scenarios $\xi_1, \ldots, \xi_S$ sampled from $\mathbb{P}$, the expectation is replaced by the sample mean, which gives
\begingroup
\setlength{\abovedisplayskip}{2pt}\setlength{\belowdisplayskip}{2pt}%
\begin{equation}
\eqlab{(SAA)}{\min_{x \in \mathcal{X}} \Big\{ c^{\top} x + \frac{1}{S}\sum_{s=1}^S Q(x, \xi_s) \Big\},}
\label{eq:saa}
\end{equation}
\endgroup
where $\mathcal{X} := \{x \in \{0, 1\}^{n_x} : Ax \leq b \}$ and  $\xi_s := (q_s, T_s, W_s, h_s)$. By creating a separate copy of the second-stage variables for each scenario, (\ref{eq:saa}) can be written as a single mixed-integer program (MIP), its extensive form (EF)~\eqref{EF}: 
\begin{equation}
\min_{x,\{y_s\}_{s=1}^S}
\Big\{
c^T x + \frac{1}{S}\sum_{s=1}^S q_s^T y_s
: \;
x \in \mathcal{X}, \;
T_s x + W_s y_s \leq h_s, \; y_s \in \mathbb{R}^{n_y}, \; s = 1, \ldots, S
\Big\}
\label{EF}
\end{equation}

For ease of exposition, we use the equal SAA weights $1/S$; the method extends to scenario probabilities $p_s$  by replacing $1/S$ with $p_s$ in the objective and in the scenario statistics used as input features. EF~\eqref{EF} is commonly solved with off-the-shelf solvers when its size allows it. Alternatively, SAA~\eqref{eq:saa} can be solved with decomposition methods such as Benders decomposition (BD) \citep{benders1962partitioning}, known in stochastic programming as the L-shaped method \citep{vanslyke1969lshaped}. When even decomposition is too slow and a certified optimality gap is not of primary interest, heuristics such as progressive hedging \citep{rockafellar1991scenarios} or, for mine planning, multi-neighborhood simulated annealing \citep{goodfellow2016global} are used. At the same time, with the surge of interest in integrating operations research (OR) and machine learning (ML), ML-based methods have become a promising alternative; they are known as learning to optimize (L2O) \citep{tang2024learning, wang2025learning}, learning to solve \citep{fusco2026unitcommitment}, or optimization proxies \citep{van2025optimization, guan2026proxy}, and are widely explored in both communities.

In this work, we propose \texttt{L2Ofor2SP}, a method to obtain high-quality solutions of 2SP with binary first-stage variables and continuous recourse using the surrogate optimization model that has linear objective and only original first stage feasibility set. The method is generic and scalable, it does not require sampling feasible first stage solutions for training, and some of its variants do not require any labels. The only input it uses is 2SP's data from its SAA standard form (\ref{eq:saa}). 

Our main contributions are as follows: 

\begin{enumerate}
    \item \textbf{Methodological:} To the best of our knowledge, we are the first to study the use of a surrogate single-stage decision model to compute high-quality solutions of 2SP. Since this surrogate has only the variables and constraints of the original first-stage problem, it has the potential to solve 2SP models orders of magnitude faster than existing methods, which is essential in settings where the models must be solved repeatedly or in real time, e.g., for sensitivity analysis, for tuning penalties for violated soft constraints, or for obtaining high-quality solutions to warm-start decomposition algorithms or problem-specific heuristics. Moreover, we show that the single-stage surrogate is sufficiently expressive: for any 2SP instance, there exist surrogate parameters under which it recovers an optimal 2SP solution exactly.

   \item \textbf{Algorithmic:} We design two policies: (i) a \emph{score-based policy}, in which the network predicts one score per first-stage variable, used as the objective coefficient of a surrogate problem over the original first-stage feasible set, and (ii) a \emph{direct policy}, in which the network predicts a (possibly infeasible) first-stage decision that is projected onto that set. To train them, we extend two training losses from the L2O literature on single-stage deterministic models to the 2SP setting: an objective-based loss and an imitation loss. In particular, the objective-based loss is re-derived as the SAA objective of the 2SP, and we show how to obtain its (sub)gradient with respect to the first-stage variables at no extra cost beyond evaluating the loss from the dual solutions of the second-stage problems, which are already computed when evaluating the loss. Finally, all our algorithms use a bipartite graph representation of the two-stage stochastic program, based on that of mixed-integer programs of \citet{gasse2019exact}, and a GNN whose weights are shared by all nodes and edges of the same type, so that the number of learned parameters does not depend on the problem dimensions and one trained model can be applied across different instances and problem sizes. The graph contains a single copy of the recourse problem and summarizes the scenarios by statistics, so that its size, and the cost of the network, do not depend on the number of scenarios.

        \item \textbf{Empirical:} We evaluate the performance of our method's variants on two families of 2SP problems: stochastic capacitated facility location problem (SCFLP) and simultaneous stochastic optimization of mining complexes (SSOMC). The former is classical in SP literature while the latter is a complex problem practically relevant in the mining industry with first-stage of it being NP-hard scheduling problem on its own with hard physical constraints. We benchmark our methods against (i) the best of four standard variants of Benders decomposition for each problem, which we call the reference; (ii) the expected-value (EV) problem, in which the uncertain parameters are replaced by their means, whose solving time also serves as a proxy for that of learning-based methods that solve the problem for one or a few representative scenarios selected by a trained model \citep{bengio2020learning, wu2022learning, wu2024hgcn2sp}; and (iii) Neur2SP \citep{patel2022neur2sp}, which we extend to the amortized setting. A single model of each method, trained on small instances, is applied without retraining to instances with up to 25 times more first-stage variables and 50 times more scenarios. Both policies are, on average, one to three orders of magnitude faster than the reference. In particular, the score-based policy trained with the objective-based loss is on average 1005 times (SCFLP) and 123 times (SSOMC) faster than the reference, at a small cost in accuracy: its average shortfall to the reference is 0.2\% on SCFLP and 8.1\% on SSOMC, the smallest of all methods on SSOMC (14.5\% for EV and 22.6\% for Neur2SP, which are also 166 and 52 times slower, respectively).
\end{enumerate}

The remainder of the paper is organized as follows. Section~\ref{sec:literature} reviews the related literature. Section~\ref{sec:oos} presents the \texttt{L2Ofor2SP} framework: the learning problem, the two policies and two training losses, and the graph representation and the GNN. Section~\ref{sec:num} describes the experimental setup, Section~\ref{sec:results} reports the results, and Section~\ref{sec:conc} concludes.

\section{Related literature}\label{sec:literature}

Our method draws on three lines of work: (i) learning to optimize and decision-focused learning, (ii) learning surrogate optimization problems, and (iii) learning-based methods for two-stage stochastic programs.

\subsection{Learning to optimize and decision-focused learning}
\label{sec:lit_l2o}

Many decision problems require solving related instances of the same optimization model repeatedly, with only the data changing between them. L2O methods learn from this common structure: the cost of training is spread over many instances, and each new solution is obtained by a fast prediction instead of a full solve \citep{tang2024learning, wang2025learning}. The same idea appears under several names, including amortized optimization \citep{amos2023tutorial} and optimization proxies  \citep{chen2023end, van2025optimization}. \citet{amos2023tutorial}, \citet{bertsimas2022online}, and \citet{van2025optimization} describe the task as learning the mapping from the parameters of a parametric optimization problem to its optimal solution.

Two types of training loss are used. An \emph{imitation loss} compares the prediction with an optimal solution computed offline for each training instance; \citet{amos2023tutorial} calls it regression-based, and training with it is called supervised learning by \citet{van2025optimization} and learning by demonstration by \citet{bengio2021machine}. An \emph{objective-based loss} evaluates the objective of the original problem at the prediction and therefore needs no solved instances; \citet{amos2023tutorial} calls it objective-based loss, training with it is called self-supervised learning in the optimization-proxy literature \citep{park2023self, chen2023end, van2025optimization}, and it is close to what \citet{bengio2021machine} call learning by experience, which they discuss mainly in a reinforcement-learning setting.

The objective-based loss is related to decision-focused learning (DFL), developed mainly for contextual stochastic optimization (CSO), in which a model predicts the uncertain parameters of an optimization problem from contextual features \citep{sadana2023survey}. A prediction loss, such as the squared error of the predicted parameters, ignores whether (and how) an error changes the resulting decision: two predictions with the same error can lead to decisions of very different quality \citep[Figure~1]{elmachtoub2022smart}, \citep[Example~1]{mandi2023decision}. DFL instead trains the model on the quality of the resulting decision, with a task loss, the CSO counterpart of our objective-based loss \citep{donti2017task, elmachtoub2022smart, mandi2023decision}; in this sense, the imitation loss is a prediction loss on the decision. Neither approach dominates: estimate-then-optimize is preferable when the model class is well specified, and the integrated approach when it is misspecified \citep{elmachtoub2023estimate}, which motivates our study of both losses. Most of these methods address single-stage problems and enforce feasibility after the prediction, by completion and gradient-based correction steps \citep{donti2021dc3} or by repair layers, which are specific to the problem \citep{chen2023end} or can be viewed as projections onto the feasible set \citep{van2025optimization}; our score-based policy instead optimizes over the first-stage feasible set during training explicitly, and both policies presented in this paper apply to any two-stage stochastic program with binary first-stage variables and continuous recourse.

\subsection{Learning surrogate optimization problems}
\label{sec:lit_surrogate}

Instead of predicting a solution or the parameters of the original problem, a model can predict the parameters of a different, easier optimization problem whose solution is then used as the decision. \citet{wang2020automatically} learn, jointly with the predictive model, a low-dimensional linear reparameterization of the decision variables, so that decision-focused training scales to large problems. \citet{lin2026smooth} consider contextual stochastic optimization over convex feasible sets, in which a network outputs latent intermediate parameters of a regularized problem whose solution is the decision. The closest work to ours is SurCo \citep{ferber2023surco}, for combinatorial problems with a nonlinear objective over a linear feasible region. Like our score-based policy, it predicts the costs of a linear surrogate over the original feasible region, and, like our objective-based loss, it trains the predictor on the original objective at the surrogate solution, so that no labeled solutions are needed. These surrogate costs, our scores, and the latent parameters of \citet{lin2026smooth} are chosen for the quality of the resulting decision, not as estimates of the data; such costs can also be easier to learn than solutions, since a map from instances to discrete solutions can have an infinite Lipschitz constant, whereas a map to surrogate costs can be Lipschitz continuous \citep{ferber2023surco}.

Our work differs from these methods in three aspects. (i) With a linear surrogate, the solution is always a vertex of the feasible region, whereas the optimal solution of a nonlinear objective may lie on its boundary or in its interior; \citet[Section~3.1]{ferber2023surco} note this limitation and leave it for future work, and a low-dimensional reparameterization \citep{wang2020automatically} may exclude the optimal solution altogether. We add the quadratic regularizer of \citet{wilder2019melding} to the surrogate, so that every point of the feasible set, whether a vertex, a boundary point, or an interior point, is the unique surrogate solution for some scores. This overcomes the limitation noted by \citet{ferber2023surco} not only in training, over the continuous relaxation, but also at deployment, for any first-stage feasible set: the deployment problem is a convex QP for continuous first-stage variables and a mixed-integer QP for general integers, and it remains linear for binary variables. (ii) \citet{ferber2023surco} mention stochastic optimization as a direction for future work, and the other methods address single-stage problems. Our work is designed for generic 2SPs, and we show how to compute (sub)gradients of the objective-based loss in this setting from the dual solutions of the recourse problems. (iii) The predictors of SurCo are designed for each application, with problem-specific inputs, the reparameterization of \citet{wang2020automatically} is tied to the dimension of one problem, and the network of \citet{lin2026smooth} maps a context vector of fixed dimension, whereas our network is defined from the generic form of a 2SP: the same architecture applies to any problem class with binary first-stage variables and linear recourse, and a trained model applies to instances of different sizes.

\subsection{Learning-based methods for two-stage stochastic programs}
\label{sec:lit_2sp}

Learning-based methods for two-stage stochastic programs can be grouped by the object they learn. A first line of work learns a compact representation of the scenario set: \citet{bengio2020learning} predict a representative scenario using scenario statistics as features and solve the associated deterministic problem at deployment. \citet{wu2022learning} learn latent representations of the scenarios with a conditional variational autoencoder and cluster them to select representative scenarios. HGCN2SP \citep{wu2024hgcn2sp} encodes each scenario, together with the first-stage problem, as a bipartite graph, connects the scenarios in a graph weighted by their similarity, and selects an ordered subset of the scenarios with a policy trained by reinforcement learning; the extensive form over the selected scenarios is then solved at deployment.  A second line learns an approximation of the second-stage value function and embeds it in the first-stage problem. Neur2SP learns a neural approximation of the expected recourse value from recourse costs computed at sampled first-stage decisions, and embeds the trained ReLU network in the first-stage model as a mixed-integer program \citep{patel2022neur2sp}; \citet{shao2026neural} apply this approach to stochastic unit commitment. ICNN-enhanced 2SP replaces the general network with an input-convex neural network (ICNN) \citep{amos2017input}, whose epigraph has an LP representation, which avoids the binary variables required by a ReLU embedding \citep{liu2026icnn2sp}. Learning has also been combined with Benders decomposition: \citet{larsen2024fast} replace the exact second-stage solutions in the L-shaped method with fast supervised predictions, a heuristic that trades a small loss of accuracy for speed, whereas \citet{fusco2026unitcommitment}, for stochastic unit commitment, embed an ICNN recourse value prediction in the master problem and correct its solution with exact Benders cuts, which certifies its quality. \citet{anhnguyen2024gvf} learn the value function without recourse value labels: they characterize a generalized LP value function with a fixed constraint matrix and varying objective and right-hand-side vectors, and use this structure to construct a Dual-Stack Model. Since the right-hand side of the recourse problem depends on the first-stage decision, training still requires sampled first-stage decisions. 

First, these methods differ from ours in what varies between instances and in how they are trained. Most value-function models are trained for a fixed base problem: the first-stage data, the recourse matrix, and the problem dimensions are fixed, and only the scenarios vary between training instances \citep{patel2022neur2sp, liu2026icnn2sp, shao2026neural, fusco2026unitcommitment}. The Dual-Stack Model of \citet{anhnguyen2024gvf} fixes the first-stage data, recourse matrix and the problem dimensions but allows the recourse costs and right-hand sides to vary.  In contrast, our predictor receives the entire instance, so all first- and second-stage data, as well as the problem dimensions, may change between instances. 

Second, all of these methods approximate, in the deployed model or in the solution process, the recourse function or another stochastic-programming component; value-function models, in particular, are fitted to recourse costs at sampled first-stage decisions, that is, with a prediction loss (Section~\ref{sec:lit_l2o}), which measures the fit of the recourse function, not the quality of the decision obtained by optimizing over it.  By contrast, \texttt{L2Ofor2SP} learns a \emph{decision-equivalent} surrogate objective: an objective whose values may differ from the SAA objective, but whose optimizer over the original first-stage feasible set is the same or has small regret. As a result, the deployed model adds no variables or constraints to the first-stage problem. We finally note that an extended abstract of an early version of this work \citep{shchichko2026loforsp} applied the score-based policy to small open-pit mine planning instances, with a network designed for that problem, without theoretical results, and compared it only with the extensive form and a mining heuristic. The present paper adds the theory of the surrogate and of the objective-based loss (Section~\ref{sec:variants}), the direct policy, a graph representation of generic 2SPs whose size does not depend on the number of scenarios, a second problem family, stronger benchmarks, and the application of a single trained model to much larger instances.

\section{The \texttt{L2Ofor2SP} Framework}\label{sec:oos}

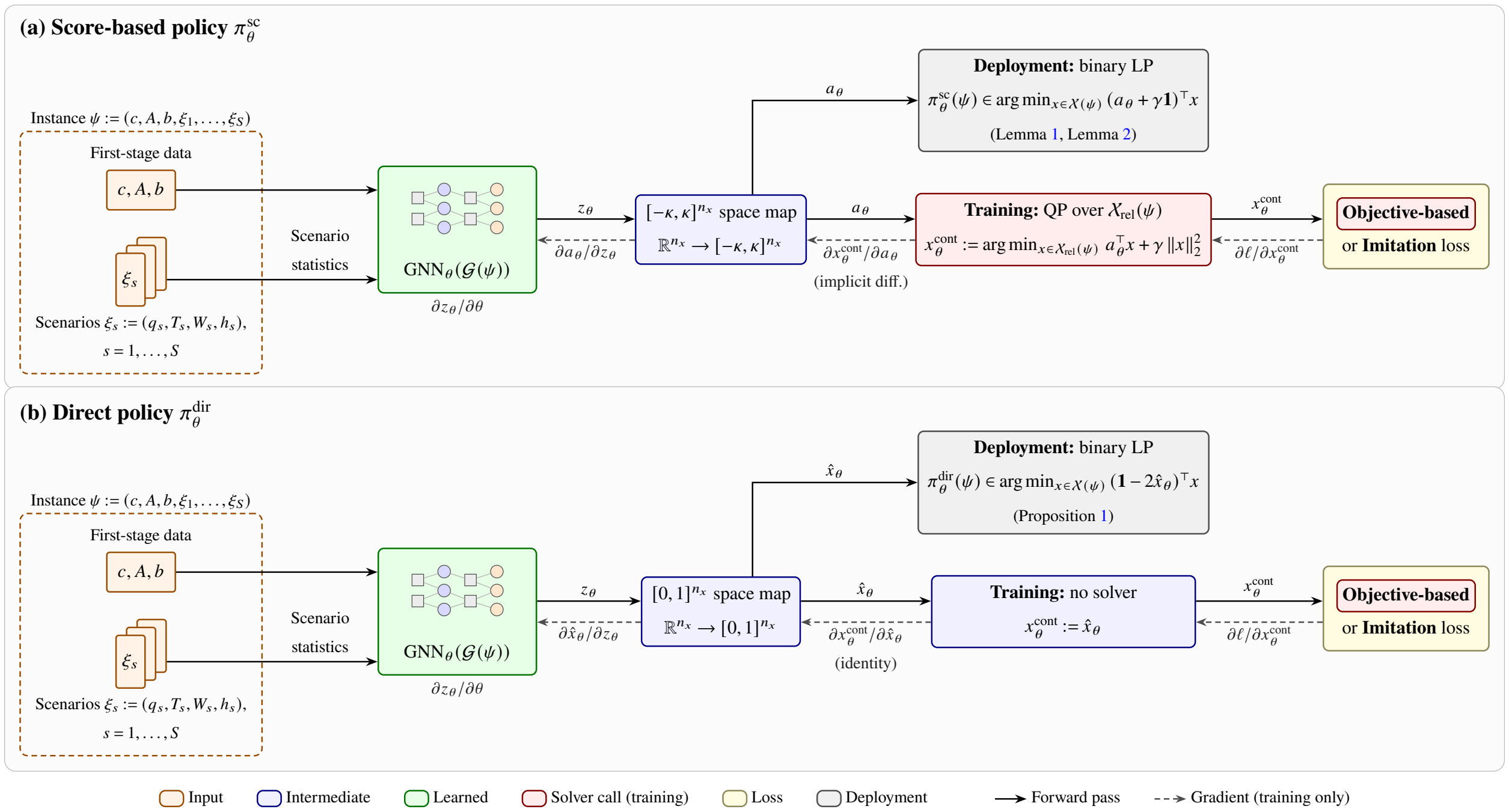
\begin{figure}[t]
\centering
\resizebox{\linewidth}{!}{%
\pgfdeclarelayer{figmid}\pgfsetlayers{background,figmid,main}%
\begin{tikzpicture}[
  font=\small,
  base/.style={rounded corners=3pt,draw,thick,align=center,inner sep=5pt,minimum height=1.2cm},
  inp/.style={base,fill=orange!10,draw=orange!60!black},
  lrn/.style={base,fill=green!10,draw=green!45!black},
  vec/.style={base,fill=blue!6,draw=blue!50!black},
  sol/.style={base,fill=red!7,draw=red!50!black},
  dep/.style={base,fill=gray!12,draw=gray!60!black},
  lss/.style={base,fill=yellow!14,draw=yellow!45!black},
  card/.style={rectangle,rounded corners=1.5pt,draw=orange!60!black,fill=orange!10,thick,minimum width=0.55cm,minimum height=1.0cm},
  gcon/.style={rectangle,draw=black!70,fill=gray!15,minimum size=2.2mm,inner sep=0pt},
  gvar/.style={circle,draw=black!70,minimum size=2.4mm,inner sep=0pt},
  fw/.style={-{Stealth[length=2.2mm]},thick},
  bw/.style={-{Stealth[length=2mm]},thick,densely dashed,gray!60!black},
  lbl/.style={font=\footnotesize,text=gray!25!black,align=center},
  cpt/.style={font=\footnotesize,align=center},
  lane/.style={font=\bfseries,anchor=north west,align=left}]
\newcommand{\PanelInput}[1]{%
  \node[card,minimum width=1.3cm,minimum height=0.75cm] (#1fs) at (0,0.75) {$c,A,b$};
  \node[cpt,anchor=south] (#1fsl) at (#1fs.north) {First-stage data};
  \foreach \k in {2,1,0} \node[card] (#1sc\k) at ($(-0.2,-0.95)+(0.2*\k,0.15*\k)$) {};
  \node at (#1sc0) {$\xi_s$};
  \node[cpt,anchor=north] (#1scl) at ($(#1sc0.south)+(0.2,-0.02)$) {Scenarios $\xi_s:=(q_s,T_s,W_s,h_s)$,\\ $s=1,\dots,S$};
  \node[draw=orange!60!black,densely dashed,thick,rounded corners=4pt,inner sep=4pt,fit=(#1fs)(#1fsl)(#1scl)(#1sc2)] (#1psi) {};
  \node[cpt,anchor=south,inner sep=2pt] at (#1psi.north) {Instance $\psi:=(c,A,b,\xi_1,\dots,\xi_S)$};
  \node[lrn,minimum width=3.0cm,minimum height=2.4cm] (#1gnn) at (6.0,0) {};
  \begin{scope}[shift={($(#1gnn.center)+(-0.75,0.4)$)}]
    \foreach \n/\y in {1/0.2,2/-0.2} \node[gcon] (#1gk\n) at (0,\y) {};
    \foreach \n/\y in {1/0.36,2/0,3/-0.36} \node[gvar,fill=blue!15] (#1gx\n) at (0.5,\y) {};
    \foreach \n/\y in {1/0.2,2/-0.2} \node[gcon] (#1gr\n) at (1.0,\y) {};
    \foreach \n/\y in {1/0.36,2/0,3/-0.36} \node[gvar,fill=orange!20] (#1gy\n) at (1.5,\y) {};
    \foreach \a/\b in {gk1/gx1,gk1/gx2,gk2/gx2,gk2/gx3,gx1/gr1,gx2/gr2,gx3/gr2,gr1/gy1,gr1/gy2,gr2/gy2,gr2/gy3} \draw[gray!60] (#1\a) -- (#1\b);
  \end{scope}
  \node[anchor=south] at ($(#1gnn.south)+(0,0.12)$) {$\mathrm{GNN}_\theta(\mathcal G(\psi))$};
  \node[lbl,anchor=north,inner sep=3pt] at (#1gnn.south) {$\partial z_\theta/\partial\theta$};
  \draw[fw] (#1fs.east) -- (#1fs.east -| #1gnn.west);
  \draw[fw] (#1sc2.east |- #1sc0.east) -- (#1sc0.east -| #1gnn.west);
  \node[cpt,above=1pt] at ($(#1sc0.east -| #1psi.east)!0.5!(#1sc0.east -| #1gnn.west)$) {Scenario\\ statistics};
}
\newcommand{\PanelLoss}[1]{%
  \node[sol,minimum height=0.6cm,inner sep=3pt] (#1Lo) at (24.0,0.3) {\textbf{Objective-based}};
  \node[anchor=north,inner sep=2pt] (#1Li) at ($(#1Lo.south)+(0,-0.08)$) {or \textbf{Imitation} loss};
  \begin{pgfonlayer}{figmid}
  \node[lss,inner sep=7pt,fit=(#1Lo)(#1Li)] (#1L) {};
  \end{pgfonlayer}
}
\newcommand{\FwBw}[5]{%
  \coordinate (fbA) at ($(#1.east)+(0,0.2)$); \coordinate (fbB) at ($(#1.east)+(0,-0.2)$);
  \draw[fw] (fbA) -- (fbA -| #2.west) node[midway,above,font=\footnotesize,inner sep=2pt] {#3};
  \draw[bw] (fbB -| #2.west) -- (fbB) node[midway,below,lbl,inner sep=2pt] {#4};
}
\begin{scope}
\PanelInput{A}
\node[vec,minimum width=2.8cm] (Aa) at (11.0,0) {$[-\kappa,\kappa]^{n_x}$ space map\\[1pt] $\mathbb R^{n_x}\to[-\kappa,\kappa]^{n_x}$};
\node[sol,minimum width=5.0cm] (Aqp) at (17.5,0) {\textbf{Training:} QP over $\mathcal X_{\rm rel}(\psi)$\\[1pt] $x^{\rm cont}_\theta:=\arg\min_{x\in\mathcal X_{\rm rel}(\psi)}\, a_\theta^\top x+\gamma\,\|x\|_2^2$};
\node[dep,minimum width=5.0cm] (Alp) at (17.5,2.45) {\textbf{Deployment:} binary LP\\[1pt] $\pi^{\rm sc}_\theta(\psi)\in\arg\min_{x\in\mathcal X(\psi)}\,(a_\theta+\gamma\mathbf 1)^\top x$\\[1pt] {\footnotesize (Lemma~\ref{lem:recovery_strict_convex}, Lemma~\ref{cor:linear_collapse})}};
\PanelLoss{A}
\FwBw{Agnn}{Aa}{$z_\theta$}{$\partial a_\theta/\partial z_\theta$}{}
\FwBw{Aa}{Aqp}{$a_\theta$}{$\partial x^{\rm cont}_\theta/\partial a_\theta$\\ (implicit diff.)}{}
\FwBw{Aqp}{AL}{$x^{\rm cont}_\theta$}{$\partial\ell/\partial x^{\rm cont}_\theta$}{}
\draw[fw] ($(Aa.north)+(0.6,0)$) |- (Alp.west) node[pos=0.75,above,font=\footnotesize,inner sep=2pt] {$a_\theta$};
\coordinate (Ac1) at ($(Alp.north)+(0,0.55)$); \coordinate (Ac2) at ($(Ascl.south)+(0,-0.05)$); \coordinate (Ac3) at ($(Ascl.west)+(-0.1,0)$);
\begin{scope}[on background layer]
\node[draw=gray!55,fill=gray!3,rounded corners=6pt,inner sep=8pt,fit=(Apsi)(Afsl)(Ascl)(Asc0)(Alp)(AL)(Ac1)(Ac2)(Ac3)] (PA) {};
\end{scope}
\node[lane] at ($(PA.north west)+(0.15,-0.12)$) {(a) Score-based policy $\pi^{\rm sc}_\theta$};
\end{scope}
\begin{scope}[yshift=-7.25cm]
\PanelInput{B}
\node[vec,minimum width=2.8cm] (Bx) at (11.0,0) {$[0,1]^{n_x}$ space map\\[1pt] $\mathbb R^{n_x}\to[0,1]^{n_x}$};
\node[vec,minimum width=5.0cm] (Bdc) at (17.5,0) {\textbf{Training:} no solver\\[1pt] $x^{\rm cont}_\theta:=\hat x_\theta$};
\node[dep,minimum width=5.0cm] (Blp) at (17.5,2.45) {\textbf{Deployment:} binary LP\\[1pt] $\pi^{\rm dir}_\theta(\psi)\in\arg\min_{x\in\mathcal X(\psi)}\,(\mathbf 1-2\hat x_\theta)^\top x$\\[1pt] {\footnotesize (Proposition~\ref{prop:l1l2equiv})}};
\PanelLoss{B}
\FwBw{Bgnn}{Bx}{$z_\theta$}{$\partial\hat x_\theta/\partial z_\theta$}{}
\FwBw{Bx}{Bdc}{$\hat x_\theta$}{$\partial x^{\rm cont}_\theta/\partial\hat x_\theta$\\ (identity)}{}
\FwBw{Bdc}{BL}{$x^{\rm cont}_\theta$}{$\partial\ell/\partial x^{\rm cont}_\theta$}{}
\draw[fw] ($(Bx.north)+(0.6,0)$) |- (Blp.west) node[pos=0.75,above,font=\footnotesize,inner sep=2pt] {$\hat x_\theta$};
\coordinate (Bc1) at ($(Blp.north)+(0,0.55)$); \coordinate (Bc2) at ($(Bscl.south)+(0,-0.05)$); \coordinate (Bc3) at ($(Bscl.west)+(-0.1,0)$);
\begin{scope}[on background layer]
\node[draw=gray!55,fill=gray!3,rounded corners=6pt,inner sep=8pt,fit=(Bpsi)(Bfsl)(Bscl)(Bsc0)(Blp)(BL)(Bc1)(Bc2)(Bc3)] (PB) {};
\end{scope}
\node[lane] at ($(PB.north west)+(0.15,-0.12)$) {(b) Direct policy $\pi^{\rm dir}_\theta$};
\end{scope}
\newcommand{\lgbox}[1]{\tikz[baseline={([yshift=-0.55ex]X.center)}]\node[#1,minimum height=0.3cm,minimum width=0.45cm,inner sep=0pt](X){};}
\node[font=\footnotesize,anchor=north] (leg1) at ($(PB.south)+(0,-0.2)$) {\lgbox{inp}\ Input\qquad \lgbox{vec}\ Intermediate\qquad \lgbox{lrn}\ Learned\qquad \lgbox{sol}\ Solver call (training)\qquad \lgbox{lss}\ Loss\qquad \lgbox{dep}\ Deployment\qquad\qquad \tikz[baseline=-0.5ex]\draw[fw](0,0)--(0.6,0);\ Forward pass\qquad \tikz[baseline=-0.5ex]\draw[bw](0,0)--(0.6,0);\ Gradient (training only)};
\end{tikzpicture}}
\caption{Overview of \texttt{L2Ofor2SP}: (a) score-based policy, (b) direct policy. The instance $\psi$ is encoded as a graph $\mathcal G(\psi)$ (Figure~\ref{fig:graph}), in which the scenarios enter through their statistics, and processed by $\mathrm{GNN}_\theta$, which returns $z_\theta\in\mathbb R^{n_x}$, one number per first-stage variable. In (a), $z_\theta$ is mapped to the scores $a_\theta$ of a surrogate problem ($\gamma>0$ is fixed, $\kappa>0$ is a hyperparameter). In (b), $z_\theta$ is mapped to a relaxed solution $\hat x_\theta$. During training, either loss is evaluated at the relaxed decision $x^{\rm cont}_\theta$, and its gradient is propagated back to the parameters $\theta$ (dashed arrows). At deployment, each policy solves one binary linear program over the original first-stage feasible set $\mathcal X(\psi)$.}
\label{fig:Pipeline}
\end{figure}

In this section, we first state the learning problem (Section~\ref{sec:problem}). We then present the two policies (score-based and direct) and the two losses with which each can be trained, an objective-based loss and an imitation loss (Section~\ref{sec:variants}). In both policies, a neural network returns a vector of size $n_x$ ($n_x$ is the number of first-stage variables). Then, at deployment, an optimization problem over the original first-stage feasible set turns this vector into a feasible first-stage decision: in the score-based policy, the output of the network is a vector of scores of a surrogate objective; in the direct policy, it forms a (possibly infeasible) first-stage solution that is projected onto the feasible set. Finally, since the number of first-stage variables and the other problem dimensions differ between instances, we describe the graph neural network (GNN) that outputs the vector of size $n_x$ for any instance (Section~\ref{sec:graph}): the instance is represented as a graph, based on the bipartite representation of mixed-integer programs, with a single copy of the recourse problem so that its size does not depend on the number of scenarios. Figure~\ref{fig:Pipeline} summarizes the framework.

\subsection{Problem statement}
\label{sec:problem}

Let each problem instance $\psi \in \Psi$ be described by its data
$\psi:=(c,A,b,\xi_1,\ldots,\xi_S)$, which consist of the deterministic first-stage parameters $(c,A,b)$ and of $S$ scenarios $\xi_s:=(q_s,T_s,W_s,h_s)$ of the second-stage parameters, sampled from the distribution $\mathbb P$. The numbers of first-stage variables $n_x$, of recourse variables $n_y$, of first-stage constraints $n_{\mathcal K}$ (rows of $Ax\le b$), of recourse constraints $n_{\mathcal R}$ (rows of $T_sx+W_sy\le h_s$), and of scenarios $S$ may all differ between instances. 
For an instance $\psi$, we write
\begingroup
\setlength{\abovedisplayskip}{3pt}\setlength{\belowdisplayskip}{3pt}%
\setlength{\abovedisplayshortskip}{3pt}\setlength{\belowdisplayshortskip}{3pt}%
\begin{equation*}
\mathcal{X}(\psi) := \{x \in \{0,1\}^{n_x} : Ax \le b\}
\qquad\text{and}\qquad
f_\psi(x) := c^\top x + \frac{1}{S}\sum_{s=1}^{S} Q(x, \xi_s)
\end{equation*}
\endgroup
for its first-stage feasible set and its SAA objective, so that~\eqref{eq:saa} reads $\min_{x \in \mathcal{X}(\psi)} f_\psi(x)$; we write $\mathcal X_{\rm rel}(\psi):=\{x\in[0,1]^{n_x}:Ax\le b\}$ for the continuous relaxation of $\mathcal X(\psi)$. We focus on binary first-stage variables; Remark \ref{Remark1} in Section \ref{sec:score_policy} and Section~\ref{sec:conc} discuss continuous and general integer ones.
\begin{assumption}[Relatively complete recourse]\label{ass:rcr}
For every instance $\psi \in \Psi$, the feasible set $\mathcal{X}(\psi)$ is nonempty, and for every $x \in \mathcal{X}(\psi)$ and every scenario $s$, the recourse problem $Q(x, \xi_s)$ is feasible and bounded.
\end{assumption}

Under Assumption~\ref{ass:rcr}, $f_\psi$ is finite on the finite set $\mathcal{X}(\psi)$, so every instance has an optimal first-stage solution $x^\ast_\psi \in \argmin_{x \in \mathcal{X}(\psi)} f_\psi(x)$, and any feasible first-stage decision can be evaluated exactly.

Let us define a \emph{policy} as a map $\pi$ that assigns a feasible first-stage decision $x \in \mathcal{X}(\psi)$ to every instance $\psi \in \Psi$. We learn a parametric policy $\pi_\theta$, where $\theta \in \Theta \subseteq \mathbb{R}^{d}$ can be the parameters of the graph neural network $\mathrm{GNN}_\theta$ of Section~\ref{sec:graph}. Given a distribution $\mathbb{Q}$ of instances over $\Psi$, the goal is to find parameters with a small expected SAA objective,
\begin{equation}
\min_{\theta \in \Theta} \; \mathbb{E}_{\psi \sim \mathbb{Q}} \bigl[ f_\psi(\pi_\theta(\psi)) \bigr],
\label{eq:policy_obj}
\end{equation}
or, equivalently, a small expected regret $f_\psi(\pi_\theta(\psi)) - f_\psi(x^\ast_\psi)$, since $f_\psi(x^\ast_\psi)$ does not depend on $\theta$ \citep{sadana2023survey}. Since the expectation over $\mathbb{Q}$ cannot be evaluated, we minimize its sample average over a training set of $M$ instances drawn from $\mathbb{Q}$ (empirical risk minimization), either unlabeled, $\mathcal D:=\{\psi_m\}_{m=1}^M$, or labeled with optimal first-stage solutions $x^\ast_m:=x^\ast_{\psi_m}$, $\mathcal D^{\rm augm}:=\{(\psi_m,x^\ast_m)\}_{m=1}^M$. The labeled set is needed only for the imitation loss of Section~\ref{sec:losses}.

\subsection{Policies and training losses}
\label{sec:variants}

We propose two policies, a score-based policy and a direct policy, which differ in how they turn the output of the network into a decision, in training and at deployment. In both, $\mathrm{GNN}_\theta$ (Section~\ref{sec:graph}) computes from the instance $\psi$ an output $z_\theta\in\mathbb R^{n_x}$, whose dimension is the number of first-stage variables of instance $\psi$. Each policy defines two decisions: a \emph{relaxed} decision $x_\theta^{\rm cont}(\psi)$ which is used only in training; and the \emph{deployed} decision $x \in\mathcal X(\psi)$ obtained with the trained policy $\pi_\theta(\psi)$. We write $\pi^{\rm sc}_\theta$ for the \emph{score-based policy} (Section~\ref{sec:score_policy}), in which $z_\theta$ is mapped to scores that define the objective of a surrogate optimization problem whose solution is  $x_\theta^{\rm cont}(\psi) \in \mathcal X_{\rm rel}(\psi)$, and $\pi^{\rm dir}_\theta$  for the \emph{direct policy} (Section~\ref{sec:direct_policy}), in which $z_\theta$ is mapped to $x_\theta^{\rm cont}(\psi) \in [0,1]^{n_x}$ directly; both are deployed by solving a binary linear program over $\mathcal X(\psi)$.  Each policy can be trained with one of two losses (Section~\ref{sec:losses}): an \emph{objective-based loss}, which evaluates the relaxed decision with the SAA objective and requires no labels, and an \emph{imitation loss}, which measures the distance between the relaxed decision and an optimal first-stage solution computed offline as a label. For brevity, we omit the dependence on $\psi$ when it is clear from the context and write, for example, $z_\theta$ and $x^{\rm cont}_\theta$, as in Figure~\ref{fig:Pipeline}.

\subsubsection{Score-based policy}
\label{sec:score_policy}
\begingroup
\setlength{\abovedisplayskip}{3pt}\setlength{\belowdisplayskip}{3pt}%
\setlength{\abovedisplayshortskip}{3pt}\setlength{\belowdisplayshortskip}{3pt}%
In the score-based policy, the GNN output defines a \emph{score} vector
\begin{equation}
a_\theta(\psi):=\kappa\,\sigma_a(z_\theta)\in[-\kappa,\kappa]^{n_x},
\label{eq:score_head}
\end{equation}
where $\kappa>0$ is a tuned scale and $\sigma_a$ is a fixed elementwise transformation with values in $[-1,1]$ that keeps the scores on the same scale for every instance, for example $\tanh$ or clipping to $[-1,1]$. We bound the scores, instead of using the raw outputs, for numerical stability of the solver in the loop, and scale them to ensure that the policy can choose the effective score which recovers optimal decision (see Lemma \ref{lem:recovery_strict_convex}). The scores, thus, define the surrogate objective
\begin{equation}
\tilde f_\theta(x;\psi):=a_\theta(\psi)^\top x+\gamma\,\|x\|_2^2,
\label{eq:compact_surrogate_objective}
\end{equation}
with a fixed $\gamma>0$, which is minimized over the relaxed feasible set in training and over the original one at deployment:
\begin{equation}
x_\theta^{\mathrm{cont}}(\psi):=\argmin_{x\in\mathcal X_{\mathrm{rel}}(\psi)}\tilde f_\theta(x;\psi)
\qquad\text{and}\qquad
\pi^{\rm sc}_\theta(\psi)\in\argmin_{x\in\mathcal X(\psi)}\tilde f_\theta(x;\psi).
\label{eq:training_decision_map}\label{eq:deployment_decision_map}
\end{equation}
\endgroup

\paragraph{Training.} Both the relaxation and the quadratic term are needed for a useful gradient: with a linear objective, the minimizer over $\mathcal X(\psi)$ or $\mathcal X_{\rm rel}(\psi)$ is piecewise constant in the scores, so its derivative is zero almost everywhere \citep{wilder2019melding}. With $\gamma>0$ and $\mathcal X_{\rm rel}$, \eqref{eq:training_decision_map} is a strictly convex quadratic program (QP) with a unique solution, which is a differentiable function of the scores almost everywhere. We therefore use it as an optimization layer \citep{amos2017optnet, agrawal2019differentiable}: the Jacobian $\partial x^{\rm cont}_\theta/\partial a_\theta$ is obtained by implicit differentiation of its KKT conditions, and the chain rule gives $\partial x^{\rm cont}_\theta/\partial\theta=(\partial x^{\rm cont}_\theta/\partial a_\theta)(\partial a_\theta/\partial z_\theta)(\partial z_\theta/\partial\theta)$, by backpropagation through $\sigma_a$ and $\mathrm{GNN}_\theta$. Adding a quadratic regularizer to the continuous relaxation is one of several remedies proposed for differentiating through linear and combinatorial problems \citep{wilder2019melding}; others include logarithmic barriers \citep{mandi2020interior}, random perturbations \citep{berthet2020learning}, and interpolation of the combinatorial solver \citep{vlastelica2020differentiation}; see \citet{kotary2021end} and \citet{mandi2023decision} for surveys. Training on a relaxation while deploying on the discrete problem has been found effective for hard combinatorial problems \citep{mandi2020smart}.

\paragraph{Deployment.} The following lemma shows that this policy class is rich enough: some scores make the surrogate recover a given point exactly, in particular an optimal solution, without approximating the recourse function.

\begin{lemma}[Score-based recovery]\label{lem:recovery_strict_convex}
Let $\gamma>0$, let $\mathcal Z\subseteq\mathbb R^{n_x}$ be any set, and let $\bar x\in\mathcal Z$. Then, for the scores $a:=-2\gamma\bar x$,
\[
\argmin_{x\in\mathcal Z}\left\{a^\top x+\gamma\,\|x\|_2^2\right\}=\{\bar x\}.
\]
\end{lemma}

\begin{proof}{Proof}
Completing the square gives, for every $x\in\mathbb R^{n_x}$, $a^\top x+\gamma\|x\|_2^2=\gamma\|x-\bar x\|_2^2-\gamma\|\bar x\|_2^2$. Since $\gamma>0$, the right-hand side is minimized over $\mathbb R^{n_x}$ exactly at $\bar x$, and because $\bar x\in\mathcal Z$, $\bar x$ is also the unique minimizer over $\mathcal Z$. \hfill\Halmos
\end{proof}

\begin{remark}\label{Remark1}
With $\bar x:=x^\ast_\psi$ and $\mathcal Z\in\{\mathcal X(\psi),\mathcal X_{\rm rel}(\psi)\}$, the same scores make both the training problem~\eqref{eq:training_decision_map} and the deployment problem~\eqref{eq:deployment_decision_map} return an optimal solution; for binary $\bar x$, these scores lie in $[-2\gamma,0]^{n_x}$, which the policy can output whenever $\kappa\ge2\gamma$. The lemma uses neither the structure of $f_\psi$ nor the convexity of $\mathcal Z$: the quadratic surrogate can recover the minimizer of any objective over any feasible set, whether it is a vertex, a boundary point, or an interior point, which a linear surrogate cannot \citep[Section~3.1]{ferber2023surco}. On binary feasible sets, considered in this paper, the quadratic term reduces to a linear one; when the framework is extended to continuous or general integer first-stage variables, it remains quadratic at deployment (see Section \ref{sec:conc} for more discussion).
\end{remark}
\begin{lemma}[Linear binary deployment]\label{cor:linear_collapse}
For every $a\in\mathbb R^{n_x}$ and every $x\in\{0,1\}^{n_x}$, $a^\top x+\gamma\,\|x\|_2^2=(a+\gamma\mathbf 1)^\top x$. Hence, the deployment problem~\eqref{eq:deployment_decision_map} is the binary linear program $\min_{x\in\mathcal X(\psi)}(a_\theta(\psi)+\gamma\mathbf 1)^\top x$: it has the variables and constraints of the original first-stage problem, and only its objective coefficients are learned.
\end{lemma}
Intuitively, the learned coefficients $a_\theta+\gamma\mathbf 1$ replace the first-stage costs $c$ and the expected recourse cost by one linear objective over the same first-stage constraints, which accounts for the effect of each first-stage variable on the recourse.

\subsubsection{Direct policy}
\label{sec:direct_policy}
In the direct policy, the GNN output is mapped to decision directly,
\begin{equation}
\hat x_\theta(\psi):=\sigma_x(z_\theta)\in[0,1]^{n_x},
\label{eq:direct_map}
\end{equation}
where $\sigma_x$ is an elementwise activation with values in $[0,1]$, for example the logistic sigmoid, a shifted softsign, or clipping to $[0,1]$.

\paragraph{Training.} The relaxed decision is $x_\theta^{\rm cont}(\psi):=\hat x_\theta(\psi)$: it relaxes integrality and no optimization problem is solved during training, so it is cheap to compute, and its Jacobian $\partial\hat x_\theta/\partial\theta=(\partial\hat x_\theta/\partial z_\theta)(\partial z_\theta/\partial\theta)$ is obtained by backpropagation through $\sigma_x$ and $\mathrm{GNN}_\theta$. However, it does not satisfy $Ax\le b$ in general. We, therefore, add a penalty on the violation of the first-stage constraints,
\begin{equation}
\zeta\,\tfrac12\bigl\|\max\{0,\bar Ax-\bar b\}\bigr\|_2^2,
\label{eq:viol_pen}
\end{equation}
where $\bar Ax\le\bar b$ is $Ax\le b$ with each row scaled by its largest coefficient, and the weight $\zeta\ge0$ is set relative to the magnitude of the subgradient of the loss. Such a penalty reduces, but does not remove, the violation, and its weight must be tuned. Alternatively, a projection layer onto $\mathcal X_{\rm rel}(\psi)$ would make direct prediction feasible with respect to the relaxed set. However, the training problem in ~\eqref{eq:training_decision_map} of the score-based policy is itself the Euclidean projection of the point $-a_\theta/(2\gamma)$ onto $\mathcal X_{\rm rel}(\psi)$ \citep{lin2026smooth}, so the direct policy with a projection layer is a special case of the score-based policy, in which this point is restricted to $[0,1]^{n_x}$; the score-based policy allows any point in $[-\rho,\rho]^{n_x}$, where $\rho:=\kappa/(2\gamma)$ is tuned (Appendix~\ref{app:rho}). We, therefore, keep the direct policy without a projection onto polyhedron $\mathcal X_{\rm rel}(\psi)$ layer in training, so that the comparison of the two policies isolates the effect of enforcing the first-stage constraints during training.

\paragraph{Deployment.} Feasibility is restored by projecting $\hat x_\theta(\psi)$ onto the feasible set $\mathcal X(\psi)$, which defines the direct policy:
\begin{equation}
\pi^{\rm dir}_\theta(\psi)\in\argmin_{x\in\mathcal X(\psi)}\|x-\hat x_\theta(\psi)\|.
\label{eq:direct_deployment}
\end{equation}
The following result shows that this projection is again a binary linear program over $\mathcal X(\psi)$, for both the $\ell_1$ and the squared $\ell_2$ distance.

\begin{proposition}[$\ell_1$/$\ell_2$ projection equivalence]\label{prop:l1l2equiv}
For $\mathcal X\subseteq\{0,1\}^{n_x}$ and $w\in[0,1]^{n_x}$,
\[
\argmin_{x\in\mathcal X}\|x-w\|_1
=
\argmin_{x\in\mathcal X}\|x-w\|_2^2
=
\argmin_{x\in\mathcal X}(\mathbf1-2w)^Tx.
\]
Thus, both projections are binary linear programs over the same feasible set.
\end{proposition}

\begin{proof}{Proof}
For binary $x_i$,
$|x_i-w_i|=w_i+(1-2w_i)x_i$ and
$(x_i-w_i)^2=w_i^2+(1-2w_i)x_i$. Summing over $i$ removes terms independent of $x$ and yields
the stated linear objective. \hfill\Halmos
\end{proof}

Hence, $\pi^{\rm dir}_\theta(\psi)\in\argmin_{x\in\mathcal X(\psi)}(\mathbf 1-2\hat x_\theta(\psi))^\top x$, and both policies are deployed by solving one binary linear program over $\mathcal X(\psi)$, with learned objective coefficients $a_\theta+\gamma\mathbf 1$ (score-based) or $\mathbf 1-2\hat x_\theta$ (direct). They differ in training: the relaxed decision of the score-based policy satisfies $Ax\le b$ by construction, whereas that of the direct policy satisfies it only approximately, through the penalty~\eqref{eq:viol_pen}.

\subsubsection{Training losses}
\label{sec:losses}
Both losses are functions of a first-stage point $x$ and are evaluated at the relaxed decision $x :=x_\theta^{\rm cont}(\psi)$ of either policy.

\paragraph{Objective-based loss.} For an instance $\psi$, the objective-based loss of a first-stage point $x$ is the SAA objective, $\ell_{\rm obj}(x;\psi):=f_\psi(x)$. For the unlabeled training set $\mathcal D=\{\psi_m\}_{m=1}^M$, let $x^{\rm cont}_m:=x^{\rm cont}_\theta(\psi_m)$ denote the relaxed decision of the policy for instance $\psi_m$. The objective-based training loss is
\begin{equation}
\mathcal L_{\mathrm{obj}}\bigl(x^{\rm cont}_1,\ldots,x^{\rm cont}_M\bigr)
:=
\frac1M\sum_{m=1}^M
\ell_{\rm obj}\bigl(x^{\rm cont}_m;\psi_m\bigr).
\label{eq:obj_loss}
\end{equation}

Since the relaxed decision need not be binary, for training with objective-based loss, the recourse must also be well defined at relaxed first-stage points.

\begin{assumption}[Relatively complete recourse for relaxed decisions]\label{ass:rcr_rel}
For every instance $\psi \in \Psi$, every scenario $s$, and every $x \in [0,1]^{n_x}$, the recourse problem $Q(x, \xi_s)$ is feasible and bounded.
\end{assumption}

For the score-based policy, it suffices that Assumption~\ref{ass:rcr_rel} holds on $\mathcal X_{\rm rel}(\psi)\subseteq[0,1]^{n_x}$. 

This loss trains directly on the quantity of interest and requires no labels \citep{amos2023tutorial}. By the chain rule, its gradient with respect to $\theta$ is $g_\psi(x^{\rm cont}_\theta)^\top\,\partial x_\theta^{\rm cont}/\partial\theta$, where $g_\psi(x)$ is a subgradient of $f_\psi$ at the relaxed decision and $\partial x_\theta^{\rm cont}/\partial\theta$ is the Jacobian as defined in  Sections~\ref{sec:score_policy} and~\ref{sec:direct_policy}. The following result shows that $g_\psi$ is given by the optimal dual solutions of the scenario recourse problems.

\begingroup
\setlength{\abovedisplayskip}{4pt}\setlength{\belowdisplayskip}{4pt}
\setlength{\abovedisplayshortskip}{2pt}\setlength{\belowdisplayshortskip}{2pt}
\begin{proposition}[Recourse-dual subgradient]\label{prop:obj-loss-gradient}
Fix $\psi$ and a first-stage point $x\in[0,1]^{n_x}$. For scenario $s$, let
\[
Q(x,\xi_s)=\min_y\{q_s^Ty:T_sx+W_sy\leq h_s\},
\]
and let $\lambda_s^*\geq0$ be any optimal multiplier under the Lagrangian convention
$q_s^Ty+\lambda_s^T(T_sx+W_sy-h_s)$. Under
Assumption~\ref{ass:rcr_rel},
\begin{equation}
T_s^T\lambda_s^*\in\partial_x Q(x,\xi_s),
\qquad
g_\psi(x):=c+\frac1S\sum_{s=1}^S T_s^T\lambda_s^*
\in\partial f_\psi(x).
\label{eq:objective_subgradient}
\end{equation}
If, for every scenario $s$, all optimal dual solutions give the same vector $T_s^\top\lambda_s^*$, and $x$ lies in the interior of the domain of $Q(\cdot,\xi_s)$, then $f_\psi$ is differentiable at $x$ and $g_\psi(x)=\nabla f_\psi(x)$.
\end{proposition}
The proof is given in Appendix~\ref{app:proof_prop2}. \endgroup

Computing $g_\psi$ thus requires solving the $S$ recourse LPs at the relaxed decision, which decompose by scenario and are solved in parallel.

\paragraph{Imitation loss.} When optimal or near-optimal first-stage solutions $x_m^*$ are available, for example from solving the extensive form or Benders decomposition offline, the labeled data set $\mathcal D^{\mathrm{augm}}=\{(\psi_m,x_m^*)\}_{m=1}^M$ can be used to train the policy to reproduce them. For an instance with label $x^\ast$, the imitation loss is $\ell_{\rm imit}(x,x^\ast):=d(x,x^\ast)$, where $d$ is a differentiable function that compares a proposed decision with a binary label, for example the squared $\ell_2$ distance or the binary cross-entropy, and the training objective is
\begin{equation}
\mathcal L_{\mathrm{imit}}\bigl(x^{\rm cont}_1,\ldots,x^{\rm cont}_M\bigr)
:=
\frac1M\sum_{m=1}^M
\ell_{\rm imit}\bigl(x^{\rm cont}_m,x_m^*\bigr).
\label{eq:imit_loss}
\end{equation}
For one instance, its gradient is $\nabla_x d(x_\theta^{\mathrm{cont}},x^*)^\top\,\partial x_\theta^{\mathrm{cont}}/\partial\theta$, which equals $2(x_\theta^{\mathrm{cont}}-x^*)^\top\partial x_\theta^{\mathrm{cont}}/\partial\theta$ for the squared $\ell_2$ distance. Imitation training solves no recourse problems, but it requires the labels $x_m^*$, which must be computed offline by solving one stochastic program per training instance. Moreover, the distance to the label does not measure the quality of a decision: a decision close to the label can have a large regret, and a decision far from it can be nearly optimal \citep{elmachtoub2022smart, mandi2023decision}.

\paragraph{Integrality push.} Both losses act on the relaxed decision, whereas the deployed decision is binary. To reduce this mismatch, we add to either loss a penalty $\eta\,\phi(x)$ on the fractionality of the relaxed decision $x=x^{\rm cont}_\theta$, where $\phi\ge0$ vanishes exactly on binary vectors (for example, $\phi(x):=\sum_{i=1}^{n_x}x_i(1-x_i)$), and $\eta\ge0$ is a tuned weight (which can be scheduled to increase with each gradient step). For the objective-based loss, the weight is set relative to the magnitude of the subgradient $g_\psi$, so that the same value of $\eta$ is meaningful across instances with different cost scales.

\paragraph{Training algorithms.} Algorithms~\ref{alg:score_policy} and~\ref{alg:direct_policy} in Appendix~\ref{app:algorithms} summarize training and deployment for the score-based and the direct policy, respectively. Both take the loss as an input, so each algorithm covers the two losses. Model selection uses only the SAA objective of the deployed decisions on validation instances, so objective-based training remains label-free throughout.

\subsubsection{Summary of policies and losses}
\label{sec:variants_summary}

Combining the two policies with the two losses gives the methods summarized in Table~\ref{tab:variants}, which we denote by Score-obj, Score-imit, Direct-obj, and Direct-imit in the tables. We propose both policies, each with either loss, because they offer different trade-offs: the score-based policy satisfies the first-stage constraints during training by construction, at the cost of one QP per instance and training step, whereas the direct policy solves no optimization problem during training; the objective-based loss requires no labels, whereas the imitation loss solves no recourse problems. Comparing the four combinations in Section~\ref{sec:results} shows the effect of each choice. 

\begin{table}[htbp]
\centering
\small
\caption{Policies and training losses\textbf{, with the names of their combinations in the tables}. All methods deploy a binary linear program over the original first-stage feasible set $\mathcal X(\psi)$.}
\label{tab:variants}
\begin{tabular}{@{}l l l l l@{}}
\toprule
Name & Policy & Loss & Solved during training & Labels \\
\midrule
Score-obj   & Score-based & Objective-based & QP layer and $S$ recourse LPs & No \\
Score-imit  & Score-based & Imitation & QP layer & Yes \\
Direct-obj  & Direct & Objective-based & $S$ recourse LPs & No \\
Direct-imit & Direct & Imitation & None & Yes \\
\bottomrule
\end{tabular}
\end{table}

\subsection{Bipartite graph representation of 2SP and GNN architecture}
\label{sec:graph}

\begin{figure}[htbp]
\centering
\begin{tikzpicture}[
  var/.style={circle,draw,thick,minimum size=7mm,inner sep=0pt,font=\small},
  con/.style={rectangle,draw,thick,minimum size=7mm,inner sep=0pt,font=\small},
  lbl/.style={font=\small\itshape,align=center,anchor=north}]
\foreach \k/\y in {1/0.9,2/-0.9} \node[con,fill=gray!15] (K\k) at (0,\y) {$\k$};
\foreach \i/\y in {1/1.8,2/0.6,3/-0.6,4/-1.8} \node[var,fill=blue!12] (V\i) at (3,\y) {$\i$};
\foreach \r/\y in {1/1.2,2/0,3/-1.2} \node[con,fill=gray!15] (R\r) at (6.5,\y) {$\r$};
\foreach \j/\y in {1/1.8,2/0.6,3/-0.6,4/-1.8} \node[var,fill=orange!15] (Y\j) at (9.5,\y) {$\j$};
\draw (K1)--(V1) (K1)--(V2) (K2)--(V3) (K2)--(V4) (K2)--(V2);
\draw (R1)--(V1) (R2)--(V2) (R3)--(V3) (R3)--(V4);
\draw (R1)--(Y1) (R1)--(Y2) (R2)--(Y2) (R2)--(Y3) (R3)--(Y3) (R3)--(Y4) (R1)--(Y4);
\node[font=\small] at (1.5,2.7) {$\mathcal E_A$};
\node[font=\small] at (4.75,2.7) {$\mathcal E_T$};
\node[font=\small] at (8,2.7) {$\mathcal E_W$};
\node[lbl] (LK) at (0,-2.4)   {First-stage\\constraints\\[2pt]\upshape$k\in\mathcal K$};
\node[lbl] (LV) at (3,-2.4)   {First-stage\\variables\\[2pt]\upshape$i\in\mathcal V$};
\node[lbl] (LR) at (6.5,-2.4) {Recourse\\constraints\\[2pt]\upshape$r\in\mathcal R$};
\node[lbl] (LY) at (9.5,-2.4) {Recourse\\variables\\[2pt]\upshape$j\in\mathcal Y$};
\node[fit=(LK)(LV)(LR)(LY),inner sep=0pt] (LAB) {};
\coordinate (base) at ($(LAB.south)+(0,-2.5mm)$);
\draw[thick,gray] (-0.7,0 |- base) -- (3.7,0 |- base) node[midway,below=1pt,font=\small,text=black]{First-stage problem};
\draw[thick,gray] (5.8,0 |- base) -- (10.2,0 |- base) node[midway,below=1pt,font=\small,text=black]{Recourse problem};
\end{tikzpicture}
\caption{Graph representation $\mathcal G(\psi)$ of a two-stage stochastic program (schematic). Squares are constraint nodes and circles are variable nodes, labeled by their index within their type. Edges in $\mathcal E_A$, $\mathcal E_T$, and $\mathcal E_W$ correspond to the nonzero entries of $A$, $T_s$, and $W_s$. Scenario-dependent data ($q_s$, $h_s$, $T_s$, $W_s$) enter as statistics over the scenarios, so the graph contains one copy of the recourse problem regardless of $S$.}
\label{fig:graph}
\end{figure}
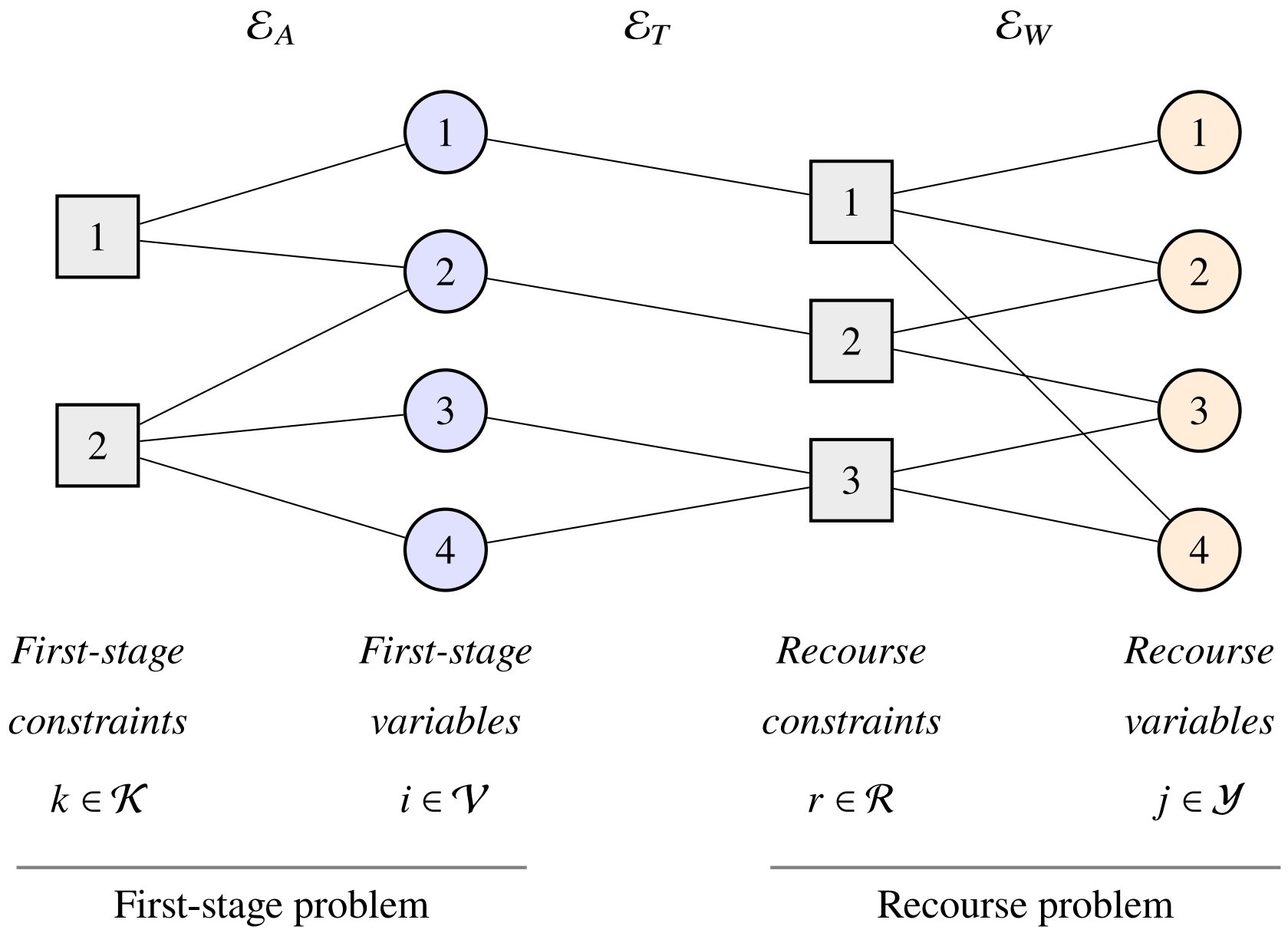

The policies of Section~\ref{sec:variants} need, for every instance $\psi$, an output $z_\theta\in\mathbb R^{n_x}$. Since $n_x$ and the other dimensions differ between instances, the network must accept instances of different sizes and return one output per first-stage variable. We, therefore, encode each instance $\psi$ as a graph, based on the bipartite representation of MIPs of \citet{gasse2019exact}, which has one node per variable, one node per constraint, and an edge for every nonzero coefficient. Applied to the extensive form~\eqref{EF}, this representation contains one copy of the recourse problem per scenario, so it grows with $S$; HGCN2SP \citep{wu2024hgcn2sp} uses such per-scenario subgraphs. Our graph $\mathcal G(\psi)$ instead contains the first-stage problem and \emph{a single copy} of the recourse problem (Figure~\ref{fig:graph}). Its nodes are the first-stage variables $\mathcal V$, the first-stage constraints $\mathcal K$ (rows of $Ax\le b$), the recourse variables $\mathcal Y$, and the recourse constraints $\mathcal R$ (rows of $T_sx+W_sy\le h_s$). Its edge sets $\mathcal E_A$, $\mathcal E_T$, and $\mathcal E_W$ join a constraint and a variable whenever the corresponding entry of $A$, or of $T_s$ or $W_s$ for some $s$, is nonzero, so that $\mathcal E_T$ links the two stages. Bounds on recourse variables and equality constraints are stored as node features rather than as additional constraint nodes.

\paragraph{Scenarios and features.} Each scenario-dependent quantity ($q_s$, $h_s$, and the entries of $T_s$ and $W_s$) enters its node or edge through four statistics over the scenarios: mean, standard deviation, minimum, and maximum. These statistics do not depend on the order or the number of scenarios, so the size of the graph, and the cost of evaluating the GNN, are independent of $S$. Table~\ref{tab:graph_data} shows where each part of $\psi$ enters the graph. Since the model is trained on instances of one size and applied to larger ones, all values are scaled to remain in a similar range across sizes: coefficients and right-hand sides per constraint, and costs per instance. No solver output is used.

\begin{table}[htbp]
\centering
\small
\caption{Where the data of an instance $\psi$ enter the graph $\mathcal G(\psi)$. ``Stats'' are the mean, standard deviation, minimum, and maximum over the $S$ scenarios.}
\label{tab:graph_data}
\begin{tabularx}{\textwidth}{@{}l l X@{}}
\toprule
Data & Location in the graph & Entered as \\
\midrule
$c$ & First-stage variable nodes $\mathcal V$ & Cost, scaled by the instance's average first-stage cost; cost relative to the variable's total coefficient in the recourse constraints and to recourse costs \\
$A$ & Edges $\mathcal E_A$ & Coefficient, scaled by the largest coefficient of its row \\
$b$ & First-stage constraint nodes $\mathcal K$ & Right-hand side, scaled by the same row factor \\
$T_s$ & Edges $\mathcal E_T$ & Summary statistics, scaled per row \\
$W_s$ & Edges $\mathcal E_W$ & Summary statistics, scaled per row \\
$h_s$ & Recourse constraint nodes $\mathcal R$ & Summary statistics, scaled per row \\
$q_s$ & Recourse variable nodes $\mathcal Y$ & Summary statistics, scaled by the instance's largest recourse cost \\
\bottomrule
\end{tabularx}
\end{table}

\paragraph{GNN.} $\mathrm{GNN}_\theta$ is a message-passing graph neural network on $\mathcal G(\psi)$, as in \citet{gasse2019exact}. Multilayer perceptrons (MLPs) embed every node and edge in $\mathbb R^H$, and $L$ layers update the embedding of each node with an MLP from the mean of the messages of its neighbors, separately for each edge set. An output MLP maps the final embedding of each first-stage variable $i\in\mathcal V$, together with a summary of the instance (the mean final embedding of each node type), to one number $z_{\theta,i}$: we write $z_\theta:=\mathrm{GNN}_\theta(\mathcal G(\psi))\in\mathbb R^{n_x}$. Every MLP is shared by all nodes or edges of its type, so the number of parameters does not depend on the numbers of variables, constraints, or scenarios, and averaging the messages, rather than summing them, keeps the embeddings on a similar scale across sizes.

\section{Experimental Setup}\label{sec:num}
All experiments were run on a server with two AMD EPYC 7763 CPUs (128 cores), 2.0~TiB of memory, and eight NVIDIA A100 GPUs with 80~GB of memory each; training used up to seven GPUs, and every timed MIP used 32 Gurobi threads, with the same setting for all methods and one instance solved at a time. The networks were implemented in JAX with Flax and Optax \citep{jax2018github}. The QP layer was solved with OSQP solver, as implemented in JAXopt \citep{jaxopt_implicit_diff}. The recourse LPs of objective-based training were solved with MPAX \citep{lu2024mpax}. Gurobi~12.0.3 \citep{gurobi} solved the problems of the benchmarks, the labels of the imitation loss, the deployment problems of all methods, and the recourse LPs with which every first-stage decision is evaluated on all scenarios of its instance. The code to reproduce all experiments will be made publicly available upon publication.

\subsection{Problem Families}
\label{sec:data}

We study two problem families; their formulations and data distributions appear in Appendix~\ref{sec:SSOMCP}.
\begin{itemize}
\item \emph{Stochastic capacitated facility location (SCFLP)} \citep{patel2022neur2sp, cornuejols1991comparison}. A binary first-stage decision opens facilities before the customer demands are observed; the continuous recourse problem assigns each customer's demand to the open facilities, and capacity shortfalls are covered at a penalty cost. An instance with $I$ facilities, $J$ customers, and $S$ scenarios is denoted by \texttt{SCFLP\_$I$\_$J$\_$S$}.
\item \emph{Simultaneous stochastic optimization of mining complexes (SSOMC)} \citep{zhang2019optimizing, goodfellow2016global, montiel2015optimizing}. Binary first-stage variables schedule the extraction of blocks over $T$ periods before the commodity prices are observed; the continuous recourse problem routes and blends the extracted material. An instance with $I$ blocks, $T$ periods, $J$ material types, and $S$ scenarios is denoted by \texttt{SSOMC\_$I$\_$T$\_$J$\_$S$}.
\end{itemize}

\subsection{Benchmarks}\label{sec:benchmarks}

We compare our four methods, the combinations of the two policies and the two losses in Table~\ref{tab:variants} (Score-obj, Score-imit, Direct-obj, and Direct-imit), with three benchmarks. Every first-stage decision is evaluated exactly, by solving the recourse LPs of all $S$ scenarios of its test instance.

\paragraph{Reference solution.} The extensive form~\eqref{EF} is too large to be solved for most test sizes, so the reference solution of each test instance is computed with the best variant of Benders decomposition (BD), which stops at a certified relative optimality gap of 2\% for SSOMC and 0.5\% for SCFLP, or after 600 seconds. Among four standard variants of BD (Appendix~\ref{app:references}), all implemented with Gurobi, we use the one that certifies the most instances in the shortest time.

\paragraph{Expected-value solution (EV).} The EV decision solves the deterministic problem in which every uncertain parameter is replaced by its mean over the $S$ scenarios. Its solving time approximates that of learning-based methods that solve the problem for one or a few representative scenarios \citep{bengio2020learning, wu2022learning, wu2024hgcn2sp}. It is solved with Gurobi to a relative gap of $10^{-4}$, with a time limit of 600 seconds, like the surrogate MIP of Neur2SP and the deployment problems of our policies.

\paragraph{Amortized Neur2SP.} Neur2SP \citep{patel2022neur2sp} learns the expected recourse value as a function of the first-stage decision and of the scenario set, and solves a MIP over the first-stage feasible set in which the trained ReLU network is embedded. We use its NN-E variant, which approximates the expected recourse value over the scenario set rather than the recourse value of each scenario: its surrogate MIP embeds one copy of the network instead of one per scenario, so it is much faster at deployment, and it generally performed better in their experiments. Their network assumes a fixed base instance, of which only the scenario set varies. We, thus, replace its scenario encoder by a GNN with the same architecture as ours (Section~\ref{sec:graph}), so that a single model applies to instances with varying data and to instances of different sizes. Specifically, the final embedding of each first-stage variable $i$ gives its weights in the $K=256$ hidden units of the ReLU network, the mean final embeddings (the instance summary, which includes the scenario statistics) give the biases of the hidden and output layers, and the output weights are shared by all instances; the surrogate MIP thus has $K$ ReLU units for every instance, whatever its size. It is trained on the expected recourse values of 5000 sampled feasible first-stage decisions per training instance, each paired with a scenario set of 20 to 180 scenarios (as opposed to 20 or 30 scenarios for training our methods), as in Neur2SP's data generation (Appendix~\ref{app:feasible_sampling}), and its surrogate MIP is solved with the fastest of several equivalent formulations of the ReLU units (Appendix~\ref{app:n2sp_mip}). We refer to it as Neur2SP in the tables.

\subsection{Data Generation, Training, and Model Selection}

For each problem, every method is trained on 800 instances of a single small size, \texttt{SCFLP\_50\_50\_30} and \texttt{SSOMC\_60\_5\_10\_20}, and is applied without retraining to all test sizes. For each method, we run a random search over ten hyperparameter configurations on 200 validation instances of the training size. Since the models are applied to larger instances, we select among five best trials on six additional instances of each test size (independent of test set). On both sets, models are compared by the geometric mean of the SAA objectives of their deployed decisions, which, unlike the arithmetic mean, is not dominated by the instances with the largest objective values, and unlike shortfall to the reference, is label-free.

\begin{table}[ht]
\centering
\footnotesize
\setlength{\tabcolsep}{3.5pt}
\begin{adjustbox}{max width=\textwidth}
\begin{tabular}{l|cccc|c|cccc|c}
\toprule
 & \multicolumn{5}{c|}{SCFLP} & \multicolumn{5}{c}{SSOMC} \\
 & \multicolumn{2}{c}{Data generation} & \multicolumn{2}{c|}{Training} & Total & \multicolumn{2}{c}{Data generation} & \multicolumn{2}{c|}{Training} & Total \\
\cmidrule(lr){2-3}\cmidrule(lr){4-5}\cmidrule(lr){7-8}\cmidrule(lr){9-10}
Method & wall-clock h & core-h & wall-clock h & GPU-h & (wall-clock h) & wall-clock h & core-h & wall-clock h & GPU-h & (wall-clock h) \\
\midrule
Neur2SP     & 1.7     & 202.3   & 1.3  & 9.0  & 3.0  & 1.0     & 122.1   & 1.7  & 11.8 & 2.7  \\
\addlinespace
\multicolumn{11}{l}{\texttt{L2Ofor2SP} (ours)} \\
Score-obj   & $<$0.01 & $<$0.01 & 1.5  & 3.0  & 1.5  & $<$0.01 & $<$0.01 & 2.6  & 5.2  & 2.6  \\
Score-imit  & 0.09    & 0.09    & 0.12 & 0.23 & 0.21 & 0.46    & 0.46    & 4.0  & 7.9  & 4.4  \\
Direct-obj  & $<$0.01 & $<$0.01 & 1.2  & 2.4  & 1.2  & $<$0.01 & $<$0.01 & 0.20 & 0.40 & 0.20 \\
Direct-imit & 0.09    & 0.09    & 0.27 & 0.54 & 0.36 & 0.46    & 0.46    & 0.10 & 0.19 & 0.56 \\
\bottomrule
\end{tabular}
\end{adjustbox}
\caption{Computational cost of one model for 1000 training instances. Data generation: one worker (one CPU core) for our policies and 128 workers for Neur2SP. Training: one trial (mean over the ten trials of the hyperparameter search), on two GPUs for our policies and seven GPUs for Neur2SP.}
\label{tab:cost}
\end{table}

Our objective-based loss needs only the instances, and the imitation loss adds one optimal first-stage solution per instance, computed with BD at a certified gap of 0.01\% (SCFLP) and 0.5\% (SSOMC). Neur2SP instead needs 5000 labelled decisions per instance, each requiring the solution of the recourse LPs at that decision, so its data generation requires two to three orders of magnitude more computation than the labels of the imitation loss (202 versus 0.09 core-hours for SCFLP, and 122 versus 0.46 for SSOMC; Table~\ref{tab:cost}); since these labels are independent, 128 parallel workers bring its wall-clock time down to one to two hours. Training one model takes from 0.10 to 4.0 wall-clock hours for our methods and 1.3 to 1.7 hours for Neur2SP, on two and seven GPUs, respectively (Table~\ref{tab:cost}): a training step of Neur2SP is cheaper than ours, since it solves no optimization problem, but its data set is 5000 times larger. Neur2SP needs these data because its surrogate MIP may select any decision in the feasible set, where the network must be accurate; with 500 sampled decisions per instance, its decisions were as good at the training size but much worse on larger instances (Appendix~\ref{app:n2sp_fewer}).

\section{Results \& Discussion} \label{sec:results}

In this section, we report the solving time and the solution quality of all methods on the test instances. For each problem, a single trained model of each method is applied without retraining to every test size: for SCFLP, $I=J\in\{50,100,200\}$ facilities and customers and $S\in\{100,500,1000\}$ scenarios, against $I=J=50$ and $S=30$ in training; for SSOMC, $I\in\{300,500\}$ blocks, $T\in\{5,15\}$ periods, $J\in\{10,15\}$ material types, and $S\in\{100,1000\}$ scenarios, against $I=60$, $T=5$, $J=10$, and $S=20$ in training. Tables~\ref{tab:res_time_scflp} and~\ref{tab:res_time_ssomc} report the average solving times, measured one instance at a time on the same machine, and Tables~\ref{tab:res_obj_scflp} and~\ref{tab:res_obj_ssomc} the shortfall of each method to the reference,
\begin{equation}
\Delta:=100\,\frac{F-F_{\rm ref}}{|F_{\rm ref}|}\ \ \text{(SCFLP)}
\qquad\text{and}\qquad
\Delta:=100\,\frac{F_{\rm ref}-F}{|F_{\rm ref}|}\ \ \text{(SSOMC)},
\label{eq:shortfall}
\end{equation}
where $F$ and $F_{\rm ref}$ are the SAA objectives of the method's solution and of the reference solution (Section~\ref{sec:benchmarks}), both evaluated exactly on all scenarios. For both problems, lower shortfall is better. The tables also report the certified optimality gap of the reference, $100\,|B-F_{\rm ref}|/|F_{\rm ref}|$, where $B$ is the bound of BD at termination; the shortfall to the optimal SAA value, relative to $|F_{\rm ref}|$, is therefore at most $\Delta$ plus this gap. In all four tables, each row is the mean over ten test instances of one size, each with its own data and scenarios. Appendix~\ref{app:time_split} splits the solving times into their components (GNN and surrogate optimization model).

\begin{table}[ht]
\centering
\caption{SCFLP: solving time per instance (seconds, mean $\pm$ std.\ over the ten test instances of each size).}
\label{tab:res_time_scflp}
\footnotesize
\setlength{\tabcolsep}{4pt}
\begin{adjustbox}{max width=\textwidth}
\begin{tabular}{lrrrrrrr}
\toprule
 & & & & \multicolumn{4}{c}{\texttt{L2Ofor2SP} (ours)} \\
\cmidrule(lr){5-8}
Size ($I$\_$J$\_$S$) & Reference$^\dagger$ & EV & Neur2SP & Score-obj & Score-imit & Direct-obj & Direct-imit \\
\midrule
50\_50\_100 & 1.0 $\pm$ 0.0 & 0.02 $\pm$ 0.01 & 0.033 $\pm$ 0.003 & 0.019 $\pm$ 0.001 & 0.020 $\pm$ 0.000 & \textbf{0.015} $\pm$ 0.000 & 0.019 $\pm$ 0.000 \\
50\_50\_500 & 5.3 $\pm$ 0.1 & 0.02 $\pm$ 0.01 & 0.035 $\pm$ 0.002 & 0.023 $\pm$ 0.000 & 0.023 $\pm$ 0.000 & \textbf{0.018} $\pm$ 0.000 & 0.022 $\pm$ 0.000 \\
50\_50\_1000 & 11.1 $\pm$ 0.2 & \textbf{0.02} $\pm$ 0.00 & 0.038 $\pm$ 0.001 & 0.027 $\pm$ 0.001 & 0.027 $\pm$ 0.001 & 0.023 $\pm$ 0.001 & 0.027 $\pm$ 0.001 \\
\addlinespace
100\_100\_100 & 3.6 $\pm$ 0.1 & 0.06 $\pm$ 0.01 & 0.042 $\pm$ 0.002 & 0.025 $\pm$ 0.000 & 0.025 $\pm$ 0.000 & \textbf{0.018} $\pm$ 0.000 & 0.024 $\pm$ 0.000 \\
100\_100\_500 & 18.7 $\pm$ 0.6 & 0.06 $\pm$ 0.01 & 0.058 $\pm$ 0.003 & 0.041 $\pm$ 0.002 & 0.040 $\pm$ 0.004 & \textbf{0.035} $\pm$ 0.002 & 0.040 $\pm$ 0.001 \\
100\_100\_1000 & 38.8 $\pm$ 1.5 & 0.06 $\pm$ 0.01 & 0.070 $\pm$ 0.003 & 0.058 $\pm$ 0.001 & 0.056 $\pm$ 0.002 & \textbf{0.052} $\pm$ 0.002 & 0.057 $\pm$ 0.001 \\
\addlinespace
200\_200\_100 & 14.5 $\pm$ 0.9 & 0.23 $\pm$ 0.03 & 0.075 $\pm$ 0.002 & 0.049 $\pm$ 0.005 & 0.046 $\pm$ 0.002 & \textbf{0.028} $\pm$ 0.001 & 0.044 $\pm$ 0.002 \\
200\_200\_500 & 77.7 $\pm$ 2.4 & 0.25 $\pm$ 0.04 & 0.131 $\pm$ 0.005 & 0.101 $\pm$ 0.005 & 0.102 $\pm$ 0.005 & \textbf{0.083} $\pm$ 0.004 & 0.098 $\pm$ 0.004 \\
200\_200\_1000 & 350.1 $\pm$ 7.3 & 0.26 $\pm$ 0.04 & 0.203 $\pm$ 0.006 & 0.175 $\pm$ 0.008 & 0.169 $\pm$ 0.005 & \textbf{0.160} $\pm$ 0.006 & 0.173 $\pm$ 0.006 \\
\midrule
Average & 57.87 & 0.109 & 0.0761 & 0.0576 & 0.0564 & \textbf{0.0480} & 0.0560 \\
\bottomrule
\end{tabular}
\end{adjustbox}
\par\smallskip{\footnotesize $^\dagger$Multi-tree multi-cut BD (Section~\ref{sec:benchmarks}); all 90 instances reached the 0.5\% gap. Average: mean over all sizes, with one more decimal than the per-size means. Bold: fastest method in each row. Networks: our GNN has $H=128$, 12 layers and MLP depth 2; Neur2SP has a GNN with $H=256$, 8 layers and MLP depth 2, and a ReLU network with one hidden layer of 256 units in its MIP. Both networks take at most 0.04\,s per instance (Appendix~\ref{app:time_split}).}
\end{table}

\paragraph{Solving time.} Tables~\ref{tab:res_time_scflp} and~\ref{tab:res_time_ssomc} report the solving times, and Table~\ref{tab:speedup} reports the speedup of Score-obj over the three benchmarks. All learned methods return a decision in a small fraction of the reference's solving time. On average, Score-obj is 1005 times faster than the reference on SCFLP (0.0576 versus 57.87 seconds) and 123 times faster on SSOMC (0.2259 versus 27.83 seconds). EV and Neur2SP are also fast on SCFLP, but not on SSOMC. On SSOMC, Neur2SP is, on average, 52 times slower than Score-obj: its surrogate MIP adds the variables and constraints of the ReLU units of its network, and on the SSOMC instances with longer time horizon and, thus, considerably more original first-stage variables, it accounts for almost all of Neur2SP's solving time (Appendix~\ref{app:time_split}). We also note that on SSOMC, EV is faster than the reference for $T=5$ but slower for $T=15$ (75 versus 53 seconds on average), likely because the reference stops at a certified gap of 2\%, whereas EV is solved to $10^{-4}$.

\begin{table}[ht]
\centering
\caption{SSOMC: solving time per instance (seconds, mean $\pm$ std.\ over the ten test instances of each size).}
\label{tab:res_time_ssomc}
\footnotesize
\setlength{\tabcolsep}{4pt}
\begin{adjustbox}{max width=\textwidth}
\begin{tabular}{lrrrrrrr}
\toprule
 & & & & \multicolumn{4}{c}{\texttt{L2Ofor2SP} (ours)} \\
\cmidrule(lr){5-8}
Size ($I$\_$T$\_$J$\_$S$) & Reference$^\dagger$ & EV & Neur2SP & Score-obj & Score-imit & Direct-obj & Direct-imit \\
\midrule
300\_5\_10\_100 & 0.5 $\pm$ 0.2 & 0.08 $\pm$ 0.07 & 0.281 $\pm$ 0.080 & \textbf{0.036} $\pm$ 0.002 & 0.042 $\pm$ 0.002 & \textbf{0.036} $\pm$ 0.002 & 0.037 $\pm$ 0.002 \\
300\_5\_10\_1000 & 3.6 $\pm$ 0.7 & 0.05 $\pm$ 0.03 & 0.249 $\pm$ 0.086 & \textbf{0.039} $\pm$ 0.003 & 0.049 $\pm$ 0.002 & 0.040 $\pm$ 0.002 & 0.042 $\pm$ 0.003 \\
300\_5\_15\_100 & 0.5 $\pm$ 0.1 & 0.05 $\pm$ 0.03 & 0.273 $\pm$ 0.080 & \textbf{0.036} $\pm$ 0.002 & 0.044 $\pm$ 0.002 & \textbf{0.036} $\pm$ 0.002 & 0.039 $\pm$ 0.003 \\
300\_5\_15\_1000 & 4.3 $\pm$ 0.6 & 0.05 $\pm$ 0.03 & 0.251 $\pm$ 0.101 & \textbf{0.041} $\pm$ 0.004 & 0.048 $\pm$ 0.004 & 0.043 $\pm$ 0.004 & 0.043 $\pm$ 0.003 \\
\addlinespace
300\_15\_10\_100 & 106.7 $\pm$ 182.8 & 166.62 $\pm$ 235.34 & 45.653 $\pm$ 48.807 & 0.465 $\pm$ 0.198 & 0.394 $\pm$ 0.089 & 1.521 $\pm$ 1.093 & \textbf{0.373} $\pm$ 0.107 \\
300\_15\_10\_1000 & 71.5 $\pm$ 71.7 & 105.37 $\pm$ 191.29 & 19.985 $\pm$ 20.538 & \textbf{0.349} $\pm$ 0.173 & 0.367 $\pm$ 0.075 & 2.098 $\pm$ 1.994 & 0.400 $\pm$ 0.111 \\
300\_15\_15\_100 & 32.4 $\pm$ 39.6 & 62.21 $\pm$ 146.97 & 14.427 $\pm$ 30.273 & \textbf{0.289} $\pm$ 0.126 & 0.339 $\pm$ 0.041 & 0.653 $\pm$ 0.518 & 0.380 $\pm$ 0.065 \\
300\_15\_15\_1000 & 72.3 $\pm$ 87.1 & 34.02 $\pm$ 63.37 & 16.755 $\pm$ 21.059 & 0.373 $\pm$ 0.115 & \textbf{0.345} $\pm$ 0.055 & 0.926 $\pm$ 0.648 & 0.413 $\pm$ 0.107 \\
\addlinespace
500\_5\_10\_100 & 0.4 $\pm$ 0.1 & 0.05 $\pm$ 0.03 & 0.276 $\pm$ 0.073 & \textbf{0.042} $\pm$ 0.003 & 0.050 $\pm$ 0.003 & 0.047 $\pm$ 0.003 & 0.045 $\pm$ 0.003 \\
500\_5\_10\_1000 & 3.8 $\pm$ 1.1 & 0.05 $\pm$ 0.01 & 0.299 $\pm$ 0.078 & \textbf{0.047} $\pm$ 0.003 & 0.057 $\pm$ 0.002 & 0.054 $\pm$ 0.003 & 0.052 $\pm$ 0.003 \\
500\_5\_15\_100 & 0.4 $\pm$ 0.1 & 0.05 $\pm$ 0.01 & 0.296 $\pm$ 0.097 & \textbf{0.042} $\pm$ 0.004 & 0.051 $\pm$ 0.004 & 0.047 $\pm$ 0.003 & 0.045 $\pm$ 0.002 \\
500\_5\_15\_1000 & 4.4 $\pm$ 0.6 & 0.05 $\pm$ 0.01 & 0.306 $\pm$ 0.060 & \textbf{0.048} $\pm$ 0.002 & 0.057 $\pm$ 0.002 & 0.054 $\pm$ 0.002 & 0.052 $\pm$ 0.002 \\
\addlinespace
500\_15\_10\_100 & 26.0 $\pm$ 22.1 & 109.44 $\pm$ 189.11 & 15.800 $\pm$ 15.586 & \textbf{0.410} $\pm$ 0.119 & 0.575 $\pm$ 0.306 & 1.324 $\pm$ 0.874 & 0.643 $\pm$ 0.107 \\
500\_15\_10\_1000 & 40.5 $\pm$ 41.3 & 29.92 $\pm$ 40.74 & 24.952 $\pm$ 26.198 & \textbf{0.432} $\pm$ 0.123 & 0.488 $\pm$ 0.103 & 1.264 $\pm$ 0.959 & 0.618 $\pm$ 0.154 \\
500\_15\_15\_100 & 20.6 $\pm$ 16.5 & 62.40 $\pm$ 61.64 & 30.803 $\pm$ 35.290 & \textbf{0.441} $\pm$ 0.192 & 0.471 $\pm$ 0.094 & 1.152 $\pm$ 0.595 & 0.638 $\pm$ 0.164 \\
500\_15\_15\_1000 & 57.4 $\pm$ 43.4 & 28.02 $\pm$ 28.93 & 17.114 $\pm$ 19.486 & 0.525 $\pm$ 0.210 & \textbf{0.447} $\pm$ 0.087 & 0.915 $\pm$ 0.388 & 0.572 $\pm$ 0.193 \\
\midrule
Average & 27.83 & 37.402 & 11.7325 & \textbf{0.2259} & 0.2390 & 0.6381 & 0.2745 \\
\bottomrule
\end{tabular}
\end{adjustbox}
\par\smallskip{\footnotesize $^\dagger$Multi-tree single-cut BD (Section~\ref{sec:benchmarks}); 159 of the 160 instances reached the 2\% gap. Average: mean over all sizes, with one more decimal than the per-size means. Bold: fastest method in each row. Networks: our GNN has $H=64$, 8 layers and MLP depth 3; Neur2SP as in Table~\ref{tab:res_time_scflp}.}
\end{table}

\begin{table}[ht]
\centering
\footnotesize
\caption{Speedup: solving time of each benchmark divided by that of Score-obj.}
\label{tab:speedup}
\begin{tabular}{l rrr rrr}
\toprule
 & \multicolumn{3}{c}{SCFLP} & \multicolumn{3}{c}{SSOMC} \\
\cmidrule(lr){2-4}\cmidrule(lr){5-7}
 & Reference & EV & Neur2SP & Reference & EV & Neur2SP \\
\midrule
Ratio of average times & 1005 & 1.9 & 1.3 & 123 & 166 & 52 \\
Per size, minimum & 53 & 0.7 & 1.2 & 9.5 & 1.0 & 6.1 \\
Per size, maximum & 2001 & 4.7 & 1.7 & 229 & 358 & 98 \\
\bottomrule
\end{tabular}
\par\smallskip{\footnotesize Computed from the mean times of Tables~\ref{tab:res_time_scflp} and~\ref{tab:res_time_ssomc}; first row from their ``Average'' row. A value below 1 means that the benchmark is faster.}
\end{table}

\paragraph{Solution quality.} On SCFLP (Table~\ref{tab:res_obj_scflp}), all learned methods are within 0.3\% of the reference, on average, against 3.41\% for EV, and the differences among them are small (e.g., 0.20\% for Score-obj, 0.09\% for Direct-obj and 0.15\% for Neur2SP). SCFLP is likely easier to learn for all of them: it has at most 200 first-stage variables, no first-stage constraints other than the binary requirements, and it has only four parametric vectors/matrices (fixed and recourse costs, capacity and demand: with recourse costs being scaled Euclidean distance between nodes located randomly uniformly in the unit square, and capacity and fixed costs being a function of demand). SSOMC is a much harder problem. Its instances differ in many more parameters than the costs, capacities, and demands of SCFLP: we vary deposits' geometry and precedence graphs, the tonnages and grades of the blocks, among others (see Appendix \ref{sec:SSOMCP}). Its first-stage problem is an NP-hard scheduling problem on its own \cite{montiel2015optimizing}, with hard physical constraints (precedence of the removal of mining blocks from the ground), and it has $I\cdot T$ first-stage variables, from 300 in training to up to 7500 at test. On SSOMC (Table~\ref{tab:res_obj_ssomc}), the score-based policy trained with the objective-based loss has the smallest average shortfall to the reference, 8.10\%, against 14.53\% for EV and 22.59\% for Neur2SP. With the time horizon as during training ($T=5$),  Score-obj, Direct-imit and Neur2SP are within about 5\% of the reference, and Neur2SP is often the best. With three times this horizon ($T=15$), however, the score-based policies stay within about 12\% of the reference, about half the shortfall of EV (22.94\%), whereas the shortfall of Neur2SP grows to 41.43\%.  The dimension of the first-stage decision explains much of this difference. Neur2SP's network is fitted on decisions sampled at the training size, but its surrogate MIP optimizes over the whole first-stage feasible set, including decisions far from any sampled one, where the predicted recourse value is unreliable (Appendix~\ref{app:n2sp_fewer}). The score-based policy instead predicts one coefficient per first-stage variable and solves the original first-stage problem with them, so it relies on no value estimate. The direct policy trained with the objective-based loss performs poorly on SSOMC (44.59\%), worse than EV, likely because its relaxed decisions violate the first-stage constraints during training, so that the SAA objective (used as a loss) rewards infeasible decisions during training unless the weight of the violation penalty~\eqref{eq:viol_pen} is well tuned (Section~\ref{sec:direct_policy}).

\begin{table}[ht]
\centering
\caption{SCFLP: cost of the reference solution (units of $10^{6}$) and shortfall of each method to it (\%, lower is better); each row is the mean over the ten test instances of one size.}
\label{tab:res_obj_scflp}
\footnotesize
\setlength{\tabcolsep}{4pt}
\begin{adjustbox}{max width=\textwidth}
\begin{tabular}{lrrrrrrrr}
\toprule
 & \multicolumn{2}{c}{Reference$^\dagger$} & \multicolumn{6}{c}{Shortfall to the reference $\Delta$ (\%)} \\
\cmidrule(lr){2-3} \cmidrule(lr){4-9}
 & & & & & \multicolumn{4}{c}{\texttt{L2Ofor2SP} (ours)} \\
\cmidrule(lr){6-9}
Size ($I$\_$J$\_$S$) & Cost (mean $\pm$ std.) & Gap (\%) & EV & Neur2SP & Score-obj & Score-imit & Direct-obj & Direct-imit \\
\midrule
50\_50\_100 & 0.63 $\pm$ 0.02 & 0.01 & 4.26 & \textbf{0.05} & 0.06 & 0.08 & 0.11 & 0.10 \\
50\_50\_500 & 0.64 $\pm$ 0.03 & 0.01 & 4.28 & 0.05 & \textbf{0.02} & 0.04 & 0.07 & \textbf{0.02} \\
50\_50\_1000 & 0.64 $\pm$ 0.02 & 0.02 & 4.36 & \textbf{0.00} & 0.03 & 0.02 & 0.09 & 0.01 \\
\addlinespace
100\_100\_100 & 1.24 $\pm$ 0.05 & 0.01 & 3.17 & \textbf{0.07} & 0.09 & 0.16 & 0.09 & 0.15 \\
100\_100\_500 & 1.26 $\pm$ 0.04 & 0.00 & 3.48 & \textbf{0.02} & 0.15 & 0.16 & 0.07 & 0.13 \\
100\_100\_1000 & 1.26 $\pm$ 0.03 & 0.00 & 3.32 & 0.04 & 0.13 & 0.19 & \textbf{0.03} & 0.07 \\
\addlinespace
200\_200\_100 & 2.46 $\pm$ 0.07 & 0.00 & 2.40 & 0.43 & 0.53 & 0.76 & \textbf{0.18} & 0.57 \\
200\_200\_500 & 2.46 $\pm$ 0.04 & 0.00 & 2.75 & 0.37 & 0.36 & 0.53 & \textbf{0.09} & 0.26 \\
200\_200\_1000 & 2.47 $\pm$ 0.06 & 0.00 & 2.67 & 0.35 & 0.41 & 0.61 & \textbf{0.05} & 0.39 \\
\midrule
Average & & 0.01 & 3.41 & 0.15 & 0.20 & 0.28 & \textbf{0.09} & 0.19 \\
\bottomrule
\end{tabular}
\end{adjustbox}
\par\smallskip{\footnotesize $^\dagger$Multi-tree multi-cut BD (Section~\ref{sec:benchmarks}); Gap: its certified optimality gap at termination (target 0.5\%). Average: mean over all sizes. Bold: best learned method in each row.}
\end{table}

\begin{table}[ht]
\centering
\caption{SSOMC: NPV of the reference solution (units of $10^{6}$) and shortfall of each method to it (\%, lower is better); each row is the mean over the ten test instances of one size.}
\label{tab:res_obj_ssomc}
\footnotesize
\setlength{\tabcolsep}{4pt}
\begin{adjustbox}{max width=\textwidth}
\begin{tabular}{lrrrrrrrr}
\toprule
 & \multicolumn{2}{c}{Reference$^\dagger$} & \multicolumn{6}{c}{Shortfall to the reference $\Delta$ (\%)} \\
\cmidrule(lr){2-3} \cmidrule(lr){4-9}
 & & & & & \multicolumn{4}{c}{\texttt{L2Ofor2SP} (ours)} \\
\cmidrule(lr){6-9}
Size ($I$\_$T$\_$J$\_$S$) & NPV (mean $\pm$ std.) & Gap (\%) & EV & Neur2SP & Score-obj & Score-imit & Direct-obj & Direct-imit \\
\midrule
300\_5\_10\_100 & 41.15 $\pm$ 10.13 & 1.44 & 11.84 & 9.82 & \textbf{2.10} & 2.89 & 43.74 & 8.46 \\
300\_5\_10\_1000 & 41.09 $\pm$ 10.10 & 0.96 & 9.06 & \textbf{4.25} & 7.19 & 13.50 & 46.67 & 5.97 \\
300\_5\_15\_100 & 48.67 $\pm$ 8.85 & 0.93 & 6.72 & 2.60 & \textbf{2.44} & 7.80 & 50.61 & 5.41 \\
300\_5\_15\_1000 & 39.97 $\pm$ 9.55 & 0.93 & 7.85 & \textbf{2.87} & 2.94 & 6.36 & 58.59 & 5.66 \\
\addlinespace
300\_15\_10\_100 & 39.65 $\pm$ 8.89 & 1.66 & 24.68 & 42.69 & \textbf{8.57} & 12.13 & 55.03 & 25.53 \\
300\_15\_10\_1000 & 39.62 $\pm$ 6.95 & 1.66 & 22.82 & 33.38 & 10.40 & \textbf{9.87} & 56.98 & 22.72 \\
300\_15\_15\_100 & 48.33 $\pm$ 13.09 & 1.70 & 19.03 & 35.68 & \textbf{9.29} & 10.02 & 35.52 & 23.77 \\
300\_15\_15\_1000 & 43.37 $\pm$ 9.52 & 1.59 & 22.03 & 42.98 & \textbf{11.09} & 12.32 & 26.01 & 25.41 \\
\addlinespace
500\_5\_10\_100 & 58.45 $\pm$ 13.69 & 0.73 & 2.59 & \textbf{1.58} & 5.13 & 10.33 & 62.55 & 3.30 \\
500\_5\_10\_1000 & 60.43 $\pm$ 15.43 & 0.83 & 3.71 & \textbf{3.30} & 9.52 & 13.70 & 63.30 & 4.59 \\
500\_5\_15\_100 & 57.61 $\pm$ 20.07 & 0.71 & 4.39 & \textbf{3.19} & 3.42 & 8.58 & 64.75 & 4.01 \\
500\_5\_15\_1000 & 65.76 $\pm$ 15.68 & 1.10 & 2.86 & \textbf{2.36} & 5.45 & 8.98 & 56.08 & 3.27 \\
\addlinespace
500\_15\_10\_100 & 62.41 $\pm$ 13.26 & 1.65 & 24.88 & 54.67 & \textbf{11.72} & 13.76 & 21.46 & 25.60 \\
500\_15\_10\_1000 & 65.10 $\pm$ 14.77 & 1.67 & 25.69 & 35.68 & 19.59 & \textbf{15.45} & 24.76 & 31.92 \\
500\_15\_15\_100 & 68.61 $\pm$ 13.86 & 1.72 & 21.42 & 39.61 & 11.28 & \textbf{7.87} & 20.23 & 27.27 \\
500\_15\_15\_1000 & 59.71 $\pm$ 9.02 & 1.58 & 22.98 & 46.78 & \textbf{9.48} & 15.57 & 27.13 & 32.63 \\
\midrule
Average & & 1.30 & 14.53 & 22.59 & \textbf{8.10} & 10.57 & 44.59 & 15.97 \\
\bottomrule
\end{tabular}
\end{adjustbox}
\par\smallskip{\footnotesize $^\dagger$Multi-tree single-cut BD (Section~\ref{sec:benchmarks}); Gap: its certified optimality gap at termination (target 2\%). Average: mean over all sizes. Bold: best learned method in each row.}
\end{table}
\paragraph{Effect of the policy and of the loss.} The four combinations show where the performance comes from. On SSOMC, with the score-based policy, the objective-based loss reduces the average shortfall from 10.57\% (Score-imit) to 8.10\% (Score-obj); with the imitation loss, the score-based policy reduces it from 15.97\% (Direct-imit) to 10.57\% (Score-imit); and with the objective-based loss, the policy matters most: 8.10\% (Score-obj) against 44.59\% (Direct-obj). Enforcing the first-stage constraints during training is thus what makes the objective-based loss effective on a problem with hard first-stage constraints. On SCFLP, whose only first-stage constraints are the binary requirements, the relaxed decisions of the direct policy are always feasible, and Direct-obj is both the most accurate (0.09\%) and the fastest (0.048 seconds on average) of all learned methods.

\FloatBarrier 

\section{Conclusion}\label{sec:conc}

We proposed \texttt{L2Ofor2SP}, a framework that learns high-quality decisions for families of two-stage stochastic programs with binary first-stage variables and continuous recourse. A graph neural network reads each instance, including its scenarios, and returns either the scores of a surrogate problem or a relaxed decision; at deployment, a single binary linear program over the original first-stage feasible set returns the decision, so every decision is feasible by construction. A model trained once on small instances was applied without retraining to much larger instances. On SCFLP, all learned methods were, on average, within 0.3\% gap to the objective function value of the best variant of Benders decomposition, even for instances that had four times more first-stage variables, 16 times more recourse variables per scenario, and 33 times more scenarios that were seen during training. On SSOMC, with up to 25 times more first-stage variables, three times longer horizons, and 50 times more scenarios, our score-based policy trained with the objective-based loss had the smallest shortfall to the best variant of Benders decomposition, on average, among all other methods (8.1\%, against 14.5\% for EV and 22.6\% for Neur2SP). Decisions were obtained in tens to hundreds of milliseconds, on average: 1005 times (SCFLP) and 123 times (SSOMC) faster than the best variant of Benders decomposition, with a training cost of a few GPU-hours. Moreover, assumptions we made on the structure of the 2SP (binary first stage and continuous recourse) can be relaxed. Neither of our proposed policies requires binary first-stage variables: Lemma~\ref{lem:recovery_strict_convex} recovers any feasible point, but deployment must then keep the quadratic objective of the score-based policy, or the $\ell_1$ or $\ell_2$ projection of the direct policy. The imitation loss needs only optimal solutions, so it also applies to integer or nonlinear recourse; with the objective-based loss, the recourse can be linearized during training, which gives approximate gradients, while the policy is validated and deployed on the original problem.

Several extensions remain. First, all models were trained on instances of a single size; training on instances of several sizes and horizons may reduce the loss of accuracy on long horizons, where the shortfall of every method grows (Section~\ref{sec:results}). Second, the relaxed decision of the quadratic surrogate is only piecewise smooth in the scores, and its derivative vanishes once it is binary, so that training progresses in jumps after long plateaus (Appendix~\ref{app:single}). Legendre-type regularizers, such as a logarithmic barrier, keep the relaxed decision in the interior of the feasible set and make it smooth \citep{lin2026smooth}, but require their own solver and differentiation scheme. Third, the objective-based loss extends beyond the expected cost: for risk-averse objectives, its subgradient is again can be re-derived from the recourse duals. Fourth, the scenario statistics summarize each coefficient separately and, therefore, ignore the dependence between coefficients, such as between the prices of different periods, which are independent in our instances; summaries that capture this dependence without making the graph grow with the number of scenarios remain to be designed. Finally, the proposed approach can also be extended to multistage stochastic problems.

\FloatBarrier

\ACKNOWLEDGMENT{This research was supported by IVADO. Computations were performed on the servers of GERAD.}

\bibliographystyle{informs2014}
\bibliography{sample}

\clearpage
\begin{APPENDICES}

\raggedbottom
\renewcommand{\theHsection}{A.\arabic{section}}
\renewcommand{\theHsubsection}{A.\arabic{section}.\arabic{subsection}}

\section{Proof of Proposition~\ref{prop:obj-loss-gradient}}
\label{app:proof_prop2}

\begin{proof}{Proof}
Fix a scenario $s$ and a first-stage point $\bar x\in[0,1]^{n_x}$. With
$\lambda_s\geq0$ associated with $T_s\bar x+W_sy-h_s\leq0$, the Lagrangian of the recourse
problem is
\[
\mathcal L_s(y,\lambda_s;\bar x)
=q_s^Ty+\lambda_s^T(T_s\bar x+W_sy-h_s)
=\lambda_s^T(T_s\bar x-h_s)
+y^T(q_s+W_s^T\lambda_s).
\]
Taking the infimum over the free recourse vector $y$ gives
\[
\inf_y\mathcal L_s(y,\lambda_s;\bar x)
=
\begin{cases}
\lambda_s^T(T_s\bar x-h_s),&q_s+W_s^T\lambda_s=0,\\
-\infty,&\text{otherwise}.
\end{cases}
\]
Consequently, the dual recourse problem is
\begin{equation}
\max_{\lambda_s\geq0}
\left\{\lambda_s^T(T_s\bar x-h_s):W_s^T\lambda_s+q_s=0\right\}.
\label{eq:recourse_dual_proof}
\end{equation}
Assumption~\ref{ass:rcr_rel} makes the primal recourse LP feasible and finite on
the training domain. Linear-programming strong duality therefore applies, and an optimal
dual solution $\lambda_s^*$ attains the same value as the primal:
\[
Q(\bar x,\xi_s)=(\lambda_s^*)^T(T_s\bar x-h_s).
\]

Let $x'\in\mathbb R^{n_x}$ be arbitrary; if the recourse problem is infeasible at $x'$, then $Q(x',\xi_s)=+\infty$ and the inequality below holds trivially. Since the dual constraints in~\eqref{eq:recourse_dual_proof} do not depend on the first-stage point, $\lambda_s^*$ is also dual feasible at $x'$, so weak duality gives a lower bound on $Q(x',\xi_s)$, while strong duality at $\bar x$ gives the value $Q(\bar x,\xi_s)$:
\begin{align*}
Q(x',\xi_s)
&\geq (\lambda_s^*)^\top(T_sx'-h_s)\\
&=Q(\bar x,\xi_s)+(T_s^\top\lambda_s^*)^\top(x'-\bar x).
\end{align*}

This is precisely the subgradient inequality, so
$T_s^T\lambda_s^*\in\partial_x Q(\bar x,\xi_s)$. Summing over scenarios, dividing
by $S$, and adding the linear first-stage term $c^Tx$ yields
\[
c+\frac1S\sum_{s=1}^S T_s^T\lambda_s^*\in\partial f_\psi(\bar x),
\]
which proves~\eqref{eq:objective_subgradient}. Equivalently, the recourse value is the
pointwise maximum of the affine dual objectives in~\eqref{eq:recourse_dual_proof}; its
subdifferential is the convex hull of the slopes induced by optimal dual solutions. If those
slopes coincide for every scenario, this hull is a singleton and $f_\psi$ is differentiable at
$\bar x$, in which case the displayed subgradient is the gradient
\citep{boyd2003subgradient, boyd2004convex}.
\hfill\Halmos
\end{proof}

\section{Training Algorithms}
\label{app:algorithms}

Algorithms~\ref{alg:score_policy} and~\ref{alg:direct_policy} give training and deployment for the score-based and the direct policy, respectively.

\begin{breakablealgorithm}{Score-based policy $\pi^{\rm sc}_\theta$: training and deployment}
\label{alg:score_policy}
\begin{algorithmic}[1]
\State \textbf{Input:} training set $\mathcal D$ (objective-based loss) or $\mathcal D^{\rm augm}$ (imitation loss); validation set; loss $\ell\in\{\ell_{\rm obj},\ell_{\rm imit}\}$; scale $\kappa$; coefficient $\gamma$; integrality weight $\eta$; number of epochs $E$; batch size $N$; optimizer
\State Initialize $\theta$ and $\theta^{\rm best}\gets\theta$
\For{$t=1,\ldots,E$}
  \For{each minibatch $\mathcal B$ of $N$ training instances}
    \For{each instance $\psi_m\in\mathcal B$}
      \State $z_\theta\gets\mathrm{GNN}_\theta(\mathcal G(\psi_m))$, \ $a_\theta\gets\kappa\,\sigma_a(z_\theta)$
        \State $x^{\rm cont}_\theta\gets\argmin_{x\in\mathcal X_{\rm rel}(\psi_m)}\{a_\theta^\top x+\gamma\,\|x\|_2^2\}$ \Comment{QP layer, \eqref{eq:training_decision_map}}
      \If{$\ell=\ell_{\rm obj}$}
        \State Solve the $S$ recourse LPs at $x^{\rm cont}_\theta$ and retrieve optimal duals $\lambda^\ast_{m,s}$
        \State $g_m\gets c_m+\frac1S\sum_{s}T_{m,s}^T\lambda^\ast_{m,s}$ \Comment{Proposition~\ref{prop:obj-loss-gradient}}
      \Else
        \State $g_m\gets\nabla_x d(x^{\rm cont}_\theta,x^\ast_m)$
      \EndIf
      \State Add the gradient of the integrality push to $g_m$
        \State $v_m\gets g_m^\top\,\frac{\partial x^{\rm cont}_\theta}{\partial a_\theta}\,\frac{\partial a_\theta}{\partial z_\theta}\,\frac{\partial z_\theta}{\partial\theta}$ \Comment{implicit differentiation of the QP, then backpropagation through $\sigma_a$ and $\mathrm{GNN}_\theta$}
    \EndFor
    \State Update $\theta$ with the average of $\{v_m:\psi_m\in\mathcal B\}$
  \EndFor
  \State Evaluate $f_\psi(\pi^{\rm sc}_\theta(\psi))$ on the validation instances; update $\theta^{\rm best}$
\EndFor
\State \textbf{Deployment} on a new instance $\psi$: return $\pi^{\rm sc}_{\theta^{\rm best}}(\psi)\in\argmin_{x\in\mathcal X(\psi)}(a_{\theta^{\rm best}}(\psi)+\gamma\mathbf 1)^Tx$
\end{algorithmic}
\end{breakablealgorithm}

\begin{breakablealgorithm}{Direct policy $\pi^{\rm dir}_\theta$: training and deployment}
\label{alg:direct_policy}
\begin{algorithmic}[1]
\State \textbf{Input:} training set $\mathcal D$ (objective-based loss) or $\mathcal D^{\rm augm}$ (imitation loss); validation set; loss $\ell\in\{\ell_{\rm obj},\ell_{\rm imit}\}$; integrality weight $\eta$; number of epochs $E$; batch size $N$; optimizer
\State Initialize $\theta$ and $\theta^{\rm best}\gets\theta$
\For{$t=1,\ldots,E$}
  \For{each minibatch $\mathcal B$ of $N$ training instances}
    \For{each instance $\psi_m\in\mathcal B$}
      \State $z_\theta\gets\mathrm{GNN}_\theta(\mathcal G(\psi_m))$, \ $x^{\rm cont}_\theta\gets\hat x_\theta\gets\sigma_x(z_\theta)$ \Comment{no solver, \eqref{eq:direct_map}}
      \If{$\ell=\ell_{\rm obj}$}
        \State Solve the $S$ recourse LPs at $x^{\rm cont}_\theta$ and retrieve optimal duals $\lambda^\ast_{m,s}$
        \State $g_m\gets c_m+\frac1S\sum_{s}T_{m,s}^T\lambda^\ast_{m,s}$ \Comment{Proposition~\ref{prop:obj-loss-gradient}}
        \State Add the gradient of the constraint-violation penalty~\eqref{eq:viol_pen} to $g_m$
      \Else
        \State $g_m\gets\nabla_x d(x^{\rm cont}_\theta,x^\ast_m)$
      \EndIf
      \State Add the gradient of the integrality push to $g_m$
       \State $v_m\gets g_m^\top\,\frac{\partial\hat x_\theta}{\partial z_\theta}\,\frac{\partial z_\theta}{\partial\theta}$ \Comment{backpropagation through $\sigma_x$ and $\mathrm{GNN}_\theta$}
    \EndFor
    \State Update $\theta$ with the average of $\{v_m:\psi_m\in\mathcal B\}$
  \EndFor
  \State Evaluate $f_\psi(\pi^{\rm dir}_\theta(\psi))$ on the validation instances; update $\theta^{\rm best}$
\EndFor
\State \textbf{Deployment} on a new instance $\psi$: return $\pi^{\rm dir}_{\theta^{\rm best}}(\psi)\in\argmin_{x\in\mathcal X(\psi)}(\mathbf 1-2\hat x_{\theta^{\rm best}}(\psi))^Tx$
\end{algorithmic}
\end{breakablealgorithm}

\section{Problems' Formulations}
\label{sec:SSOMCP}

\subsection{Two-Stage Stochastic Capacitated Facility Location Problem (SCFLP)}
\label{sec:2S_CPLP}
We consider $I$ facilities, indexed by $i$, and $J$ customers, indexed by $j$.
\begin{subequations}\label{eq:model_firststage}
\begin{align}
\min_{\,x\in\{0,1\}^I}\;
    & \sum_{i=1}^I f_i x_i
      + \mathbb{E}_{\xi}\!\left[\,Q(x,\xi)\,\right] \label{eq:cplp_1a}
\end{align}
\end{subequations}
\noindent
where the second-stage value function $Q(x,\xi)$ is given by
\begin{subequations}\label{eq:model_secondstage}
\begin{align}
Q(x,\xi):=\min_{y\in\mathbb R^{I\times J}_+,\;u\in\mathbb R^I_+}
    & \sum_{i=1}^I\sum_{j=1}^J c_{ij}\,y_{ij}+\beta\sum_{i=1}^I u_i \label{eq:cplp_2a}\\
\text{s.t.}\quad
    & \sum_{i=1}^I y_{ij}=1, \qquad j=1,\ldots,J, \label{eq:cplp_2b}\\
    & \sum_{j=1}^J d_j(\xi)\,y_{ij}-u_i\le C_i\,x_i, \qquad i=1,\ldots,I, \label{eq:cplp_2c}\\
    & 0\le y_{ij}\le 1, \qquad i=1,\ldots,I,\;j=1,\ldots,J. \label{eq:cplp_2d}
\end{align}
\end{subequations}

Here $y_{ij}$ is the fraction of customer $j$'s demand served by facility $i$, and $u_i\ge0$ is the demand assigned to facility $i$ beyond its capacity, at the penalty $\beta=1000$ per unit. For every $x\in[0,1]^I$, the recourse problem is feasible (e.g., $y_{ij}=1/I$ with $u$ large enough) and bounded, as required by Assumption~\ref{ass:rcr_rel}.

\paragraph{Data.} Facilities and customers are located uniformly at random in the unit square, and $c_{ij}$ is ten times their Euclidean distance, as in \citet{cornuejols1991comparison} but not multiplied by the demand. In each scenario, the demand $d_j(\xi)$ of each customer is drawn independently: with probability 0.75 uniformly on $[2,8]$, and with probability 0.25 uniformly on $[50,80]$. With $\bar d$ the average total demand over the scenarios of the instance divided by $I$, the capacity $C_i$ is drawn uniformly on $[0.8,1.2]\,\bar d$, and the fixed cost $f_i$ uniformly on $[0.5,1.5]\cdot0.6\,\beta\,\bar d$.

\subsection{Two-Stage Stochastic Mine Planning Model (SSOMC)}
\label{sec:2S_SSOMCP}

\noindent We use the two-stage formulation of \citet{zhang2019optimizing}, with a fixed processing capacity $\bar y^P$ instead of a decided one. The binary first-stage variable $x_{it}$ indicates whether block $i$ is extracted in period $t$, before the commodity prices are observed. For each material type $j$ and period $t$, the second-stage variables give the material sent from the mine to the processing plant ($y^{MP}_{jt}$) or to the stockpiles ($y^{MH}_{jt}$), the material reclaimed from the stockpiles to the plant ($y^{HP}_{jt}$), and the stockpile level at the end of the period ($y^{H}_{jt}$). The objective~\eqref{eq:mine_1a} maximizes the net present value (NPV): the expected discounted second-stage profit minus the discounted mining costs. Each block is extracted at most once~\eqref{eq:mine_1b} and only after its overlying blocks $\mathbb P_i$~\eqref{eq:mine_1c}; at most $\bar x$ blocks are extracted per period~\eqref{eq:mine_1d}, and the number of extracted blocks increases by at most $\zeta$ from one period to the next~\eqref{eq:mine_1e}. In each scenario $\xi$, the profit~\eqref{eq:mine_2a} is the revenue of the processed material at the price $p_t(\xi)$ minus the processing, re-handling, and holding costs. The material of type $j$ sent from the mine cannot exceed the tonnage extracted in the period~\eqref{eq:mine_2b}; the stockpiles are empty at the start~\eqref{eq:mine_2c}--\eqref{eq:mine_2d} and balanced over time~\eqref{eq:mine_2e}; the plant processes at most $\bar y^P$ per period~\eqref{eq:mine_2f}, and the grade of the blend sent to it must lie between $\underline{g}^P$ and $\bar{g}^P$~\eqref{eq:mine_2g}--\eqref{eq:mine_2h}. The notation is summarized in Table~\ref{Table MIP Not}. 
\paragraph{Data.} Every instance has its own synthetic deposit of different shape, generated under the modeling assumptions of \citet{zhang2019optimizing}.  The commodity price in each period and scenario is drawn independently from a mixture of $N(50,30^2)$, with probability 0.65, and $N(2200,500^2)$, with probability 0.35, truncated at zero, which models a low-price and a high-price regime. The detailed data generation will be available in our code repository upon publication.

\begin{subequations}\label{eq:model_firststage_mine}
\begin{breakalign}
\max_{x \in \{0,1\}^{|\mathcal{I}| \times |T|}}\;
    & - \sum_{i \in \mathcal{I}} \sum_{j \in \mathcal{J}} \sum_{t \in T} \frac{1}{(1+\gamma)^t} c_i^M q_{ij} x_{it}
      + \mathbb{E}_{\xi}\!\left[\,Q(x, \xi)\,\right] \label{eq:mine_1a}\\
\text{s.t.}\quad
    & \sum_{t\in T} x_{it}  \leq 1  &&  \forall {i \in \mathcal{I}} \label{eq:mine_1b}\\
    & x_{it} - \sum_{\hat{t}=1}^t x_{\epsilon \hat{t}}  \leq 0 &&  \forall {i \in \mathcal{I}}, {t \in T},  {\epsilon \in \mathbb{P}_i} \label{eq:mine_1c}\\
    & \sum_{i \in \mathcal{I}} x_{it} \leq \bar{x}  &&  \forall {t \in T}  \label{eq:mine_1d} \\
    & \sum_{i \in \mathcal{I}} x_{it} -  \sum_{i \in \mathcal{I}} x_{i, t-1} \leq \zeta &&  \forall {t \in \{2, ..., |T|\}}  \label{eq:mine_1e}
\end{breakalign}
\end{subequations}
\noindent where the second-stage value function $Q(x,\xi)$ is given by
\begin{subequations}\label{eq:model_secondstage_mine}
\begin{breakalign}
Q(x, \xi)\;:=\;
\max_{\substack{y^{MP}, y^{MH}, \\ y^{HP}, y^H \in \mathbb{R}^{|\mathcal{J}| \times |T|} }}\;
    & \sum_{j \in \mathcal{J}} \sum_{t \in T}\frac{1}{(1+\gamma)^t} \Big( \big( p_t(\xi) g_j - c^P \big) \big( y^{MP}_{jt} + y^{HP}_{jt} \big)    \nonumber \\
    & \qquad - c^R y^{HP}_{jt} - c^H y^H_{jt} \Big) \label{eq:mine_2a}\\
\text{s.t.}\quad
    & y_{jt}^{MP} + y_{jt}^{MH} - \sum_{i\in \mathcal{I}}q_{ij}x_{it} \leq 0 && \forall j \in \mathcal{J}, t \in T \label{eq:mine_2b} \\
    & y_{j1}^H - y_{j1}^{MH}  \leq  0 &&  \forall {j \in \mathcal{J}} \label{eq:mine_2c} \\
    & y_{j1}^{HP} = 0 &&  \forall {j \in \mathcal{J}} \label{eq:mine_2d} \\
    & y_{jt}^H - y_{j, t-1}^{H}  - y_{jt}^{MH} + y_{jt}^{HP} \leq 0   &&  \forall {j \in \mathcal{J}}, {t \in \{2, ..., |T|\}} \label{eq:mine_2e} \\
    & \sum_{j \in \mathcal{J}} (y_{jt}^{MP} + y_{jt}^{HP}) - \bar y^P \leq 0  && \forall  t \in T \label{eq:mine_2f} \\
    & \sum_{j \in \mathcal{J}} (g_j - \bar{g}^P)(y_{jt}^{MP} + y_{jt}^{HP}) \leq 0  && \forall  t \in T \label{eq:mine_2g} \\
    & \sum_{j \in \mathcal{J}} (\underline{g}^P - g_j)(y_{jt}^{MP} + y_{jt}^{HP}) \leq 0  &&  \forall  t \in T \label{eq:mine_2h} \\
    & y_{jt}^{MP}, y_{jt}^{MH}, y_{jt}^{HP}, y_{jt}^H \geq 0 &&  \forall  j \in \mathcal{J}, t \in T \label{eq:mine_2i}
\end{breakalign}
\end{subequations}

{\footnotesize
\renewcommand{\arraystretch}{1.05}
\begin{longtable}{@{}l p{11.5cm}@{}}
\caption{Notation of SSOMC in scenario-representable form}\label{Table MIP Not}\\
\toprule
\endfirsthead
\multicolumn{2}{l}{\textit{Table~\ref{Table MIP Not} (continued)}}\\
\toprule
\endhead
\bottomrule
\endlastfoot
\multicolumn{2}{l}{\textbf{Sets}} \\
\midrule
$T$ & Set of periods in planning horizon \\
$\mathcal{S}$ & Set of scenarios representing commodity price uncertainty \\
$\mathcal{I}$ & Set of blocks considered for scheduling \\
$\mathcal{J}$ & Set of material types (bins defined by the blocks' grade intervals) \\
$\mathbb{P}_i$ & Set of overlying blocks for block $i$ \\
\midrule
\multicolumn{2}{l}{\textbf{Decision variables}} \\
\midrule
$x_{it} \in \{0, 1\}$ & Binary variable indicating whether to extract block $i \in \mathcal{I}$ in time period $t \in T$ \\
$y_{jts}^{MP} \in \mathbb{R}^+$ & The amount of type material $j$ sent from the mine to the processing plant in period $t$ and for scenario $s$ \\
$y_{jts}^{MH} \in \mathbb{R}^+$ & The amount of type material $j$ sent from the mine to stockpiles in period $t$ and for scenario $s$ \\
$y_{jts}^{HP} \in \mathbb{R}^+$ & The amount of type material $j$ sent from stockpiles to the processing plant in period $t$ and for scenario $s$ \\
$y_{jts}^{H} \in \mathbb{R}^+$ & The stockpile level of type material $j$ at the end of period $t$ and for scenario $s$ \\
\midrule
\multicolumn{2}{l}{\textbf{Optimization model parameters}} \\
\midrule
$\gamma$ & The discount rate used for computing NPV \\
$q_{ij}$ & The amount (in tons) of type $j$ in block $i$ \\
$c_{i}^M$ & The cost of mining a ton of block $i$ (determined by a block's attributes such as hardness and location) \\
$p_{ts}(\xi)$ & The price of a ton of commodity in period $t$ for scenario $\xi$ \\
$g_{j}$ & The midrange grade of material type $j$ \\
$c^P$ & The unit processing cost (per ton) of converting material to the final commodity \\
$c^H$ & The unit cost (per ton) of holding materials in stockpiles \\
$c^R$ & The unit cost (per ton) of re-handling materials sent from stockpiles to the processing plant \\
$\bar{x}$ & The maximum number of blocks to be extracted in a period \\
$\zeta$ & The smoothing parameter that constraints the fluctuation of the production rate in each planning period \\
$\underline{g}^P, \bar{g}^P$ & The minimum and maximum grades allowed for the blended materials to be processed \\
$\bar{y}^P $ & The maximum tons of materials that can be processed in the processing plant\\
\end{longtable}
}

\section{Feasible First-Stage Sampling for the Neur2SP Baseline}
\label{app:feasible_sampling}

Neur2SP samples first-stage decisions by independent coin flips, with a bias redrawn for each sample from $\{0, 0.1, \ldots, 0.9\}$; these decisions are feasible by construction only when the first-stage feasible set is the unit hypercube. In SSOMC, constraints~\eqref{eq:mine_1b}--\eqref{eq:mine_1e} couple the variables across blocks and periods, so coin flips give almost no feasible decision. We therefore first compute the largest number $M$ of extracted blocks over $\mathcal X(\psi)$. For each sample, we then draw $u\sim\mathrm{Uniform}(0,1)$ and weights $w_{it}\sim\mathrm{Uniform}(0,1)$, and solve
\begin{equation}
\max_{x \in \mathcal X(\psi)} \Big\{ \sum_{i,t} w_{it}\, x_{it} \;:\; \sum_{i,t} x_{it} \le \mathrm{round}(uM) \Big\},
\label{eq:feasible_sampling}
\end{equation}
where the inequality keeps the problem feasible when no decision has exactly $\mathrm{round}(uM)$ extracted blocks. The numbers of extracted blocks of the samples thus span $[0,M]$ approximately uniformly, as the densities of Neur2SP's samples.

\FloatBarrier

\section{Reference Solutions and Additional Checks}
\label{app:references}

\subsection{Choice of the Benders variant}
\label{app:benders_choice}

The extensive form is too large for most test sizes, so the references of both problem families are computed with Benders decomposition. We compared four standard variants on the first two test instances of every SCFLP size (18 instances) and on the first test instance of every SSOMC size (16 instances): \emph{multi-tree} Benders, which solves the master problem as a MIP after every new cut, and \emph{single-tree} branch-and-cut, which adds the cuts as lazy constraints in one search tree, each with one aggregated optimality cut per iteration (single-cut) or one cut per scenario (multi-cut). All variants start from the same trivial first-stage decision (all facilities open in SCFLP; $x=0$ in SSOMC), stop at the target gap (0.5\% for SCFLP, 2\% for SSOMC) or after 600 seconds, and use 32 Gurobi threads. Multi-tree multi-cut Benders certifies all SCFLP instances in the shortest mean solving time, and multi-tree single-cut Benders all SSOMC instances (Table~\ref{tab:benders_choice}); these variants give the references of Section~\ref{sec:results} and the labels of the imitation loss.

\begin{table}[ht]
\centering
\caption{Benders variants: instances reaching the target gap within 600\,s, mean solving time per instance, and mean final certified gap.}
\label{tab:benders_choice}
\footnotesize
\begin{tabular}{lrrrrrr}
\toprule
 & \multicolumn{3}{c}{SCFLP (18 instances)} & \multicolumn{3}{c}{SSOMC (16 instances)} \\
\cmidrule(lr){2-4}\cmidrule(lr){5-7}
Variant & Certified & Solving time (s) & Gap (\%) & Certified & Solving time (s) & Gap (\%) \\
\midrule
Multi-tree, single-cut     & 16/18 & 95.0 & 0.41 & 16/16 & \textbf{15.2} & 1.36 \\
Multi-tree, multi-cut      & 18/18 & \textbf{57.6} & 0.00 & 16/16 & 104.8 & 1.01 \\
Branch-and-cut, single-cut & 16/18 & 103.8 & 0.46 & 16/16 & 69.1 & 0.94 \\
Branch-and-cut, multi-cut  & 18/18 & 98.0 & 0.04 & 12/16 & 197.8 & 1.29 \\
\bottomrule
\end{tabular}
\end{table}

\subsection{Solving time per size and per component}
\label{app:time_split}

Table~\ref{tab:res_time_split} splits the solving time of every learned method into the computation of the features and the forward pass of the network (NN), and the solution of the optimization problem that returns the decision (Opt.): the binary linear program (BLP) of our policies or the mixed-integer program (MIP) of Neur2SP. On SCFLP, the deployment problem takes about one millisecond, and the network dominates. On SSOMC, the optimization problem dominates: Neur2SP's surrogate MIP takes 11.69 seconds on average, against at most 0.60 seconds for the deployment problems of our policies. Our networks and Neur2SP's use the same type of GNN, with sizes selected by their respective hyperparameter searches. Timed with its own size and with the size of the other, every forward pass takes at most 0.04 seconds per instance, and the two sizes differ by at most 0.03 seconds, so the difference in solving time comes from the optimization problem.

\begin{table}[ht]
\centering
\caption{Solving time per instance (seconds), split into features and network (NN) and optimization problem (Opt.: MIP for Neur2SP, BLP for our policies); mean over all test sizes.}
\label{tab:res_time_split}
\footnotesize
\begin{tabular}{l rr rr}
\toprule
 & \multicolumn{2}{c}{SCFLP} & \multicolumn{2}{c}{SSOMC} \\
\cmidrule(lr){2-3}\cmidrule(lr){4-5}
Method & NN & Opt. & NN & Opt. \\
\midrule
Neur2SP     & 0.059 & 0.017 & 0.043 & 11.690 \\
\addlinespace
\multicolumn{5}{l}{\texttt{L2Ofor2SP} (ours)} \\
Score-obj   & 0.056 & 0.001 & 0.028 & 0.198 \\
Score-imit  & 0.055 & 0.001 & 0.058 & 0.181 \\
Direct-obj  & 0.047 & 0.001 & 0.040 & 0.598 \\
Direct-imit & 0.055 & 0.001 & 0.041 & 0.234 \\
\bottomrule
\end{tabular}
\end{table}

\subsection{Number of sampled decisions for Neur2SP}
\label{app:n2sp_fewer}

To assess the effect of the number of sampled decisions, we retrained the final Neur2SP models of both problems with only the first 500 of the 5000 sampled decisions of every training instance, and nothing else changed (same architecture, targets, and hyperparameters). The 500 decisions still cover all scenario sets of every instance. Table~\ref{tab:n2sp_500} compares the two models on new instances of the training size and on the first three test instances of every test size. At the training size and on the short horizon, 500 sampled decisions are enough: the shortfalls are almost the same (SSOMC 4.1\% for both at the training size, 4.5\% and 4.2\% for $T=5$). On the long horizon $T=15$, the model trained with 500 decisions is much worse (66.0\% against 38.8\%), and on the SCFLP test sizes its shortfall is about four times larger (0.52\% against 0.14\%). The number of sampled decisions therefore matters mostly where the surrogate MIP selects decisions far from the training data, on instances larger than the training instances.

\begin{table}[ht]
\centering
\caption{Neur2SP trained with 500 or 5000 sampled decisions per instance, everything else identical: shortfall of the surrogate MIP's decision to the reference (\%; mean, median, maximum).}
\label{tab:n2sp_500}
\footnotesize
\begin{tabular}{llrrrrrrr}
\toprule
 & & & \multicolumn{3}{c}{500 decisions} & \multicolumn{3}{c}{5000 decisions} \\
\cmidrule(lr){4-6}\cmidrule(lr){7-9}
Problem & Instances & $n$ & Mean & Median & Max & Mean & Median & Max \\
\midrule
SSOMC & Training size     & 9  & 4.13  & 4.10  & 9.01   & 4.14  & 4.49  & 9.30   \\
      & Test sizes, $T=5$  & 24 & 4.51  & 2.99  & 25.25  & 4.20  & 2.66  & 23.96  \\
      & Test sizes, $T=15$ & 24 & 65.96 & 69.21 & 129.72 & 38.81 & 33.54 & 106.56 \\
\addlinespace
SCFLP & Training size     & 6  & 0.15  & 0.09  & 0.48   & 0.08  & 0.07  & 0.25   \\
      & Test sizes        & 27 & 0.52  & 0.26  & 1.56   & 0.14  & 0.05  & 0.53   \\
\bottomrule
\end{tabular}
\par\smallskip{\footnotesize Training size: new instances (SSOMC: 60 blocks, 5 periods, 10 material types, $S\in\{20,100,1000\}$, 3 each; SCFLP: 50 facilities, 50 customers, $S=30$), reference: Benders decomposition as in Section~\ref{sec:benchmarks}; EV: 18.3\% (SSOMC) and 3.35\% (SCFLP). Test sizes: the first three test instances of every size of Tables~\ref{tab:res_obj_ssomc} and~\ref{tab:res_obj_scflp}.}
\end{table}

\subsection{Formulations of Neur2SP's surrogate MIP}
\label{app:n2sp_mip}
 
Neur2SP's surrogate MIP minimizes $c^\top x+\sum_{k}w_{2,k}h_k+b_2$ over $x\in\mathcal X(\psi)$, where $h_k=\max\{0,a_k\}$ and $a_k=W_{1,k}^\top x+b_{1,k}$ for the $K=256$ hidden units $k$. We compared five equivalent formulations of these units, each solved with 32 Gurobi threads to a relative gap of $10^{-4}$: (i) the general max constraint of the solver (Gurobi); (ii) the indicator formulation of the Neur2SP paper \citep[eq.~(3b)--(3h)]{patel2022neur2sp}, which splits $a_k=\hat h_k-\check h_k$ with $\hat h_k,\check h_k\ge0$ and a binary variable $z_k$ that selects which part is zero; (iii) the same split with big-$M$ constraints and $M=10^5$, as in Neur2SP public code; (iv) the same split with the unit-specific bounds $L_k\le a_k\le U_k$ implied by $x\in[0,1]^{n_x}$, and no binary variable for the units whose state is known ($U_k\le0$ or $L_k\ge0$); and (v) formulation (iv) without binary variables for the units with $w_{2,k}\ge0$ either, for which $h_k\ge a_k$ and $h_k\ge0$ suffice, since $h_k$ is minimized with a nonnegative weight. On all test instances, the two fastest, (i) and (v), took 0.05 and 0.02 seconds on average on SCFLP, and 11.69 and 12.33 seconds on SSOMC. Both reached optimality on all test instances, and the decisions of (v) coincide with those of (i) on 88 of the 90 SCFLP and 159 of the 160 SSOMC instances. On the other variants (ii-iv), the surrogate objective values differ by less than the optimality tolerance. In the main tables, Neur2SP is timed with (v) on SCFLP and (i) on SSOMC (the fastest variants).

\FloatBarrier
\section{Diagnostic experiments on the SSOMC}
\label{app:ssomc_diagnostics}

\paragraph{Fitting diagnostic.}
To separate the ability of the pipeline to \emph{optimize} from its ability to \emph{generalize},
most experiments train and evaluate on the same small set of training instances (28 instances,
or a single instance). The reported \emph{Gap} is the relative SAA gap of the deployed binary
decision to the extensive form on these instances, averaged over the last 20 epochs; \emph{Best} is
the lowest value reached. We also report the objective value of the relaxed decision (\emph{Relaxed}), the relative loss incurred
when passing from the relaxed to the binary decision (\emph{Bin.\ vs.\ rel.}), the share of
fractional relaxed variables at the end of training (\emph{Frac.}), and the share of QP solves in
which the solver reached its iteration limit (\emph{QP unsolved}). Extensive-form values are used
for reporting only; model selection is label-free throughout.

\subsection{Score scale and regularization coefficient}
\label{app:rho}

Table~\ref{tab:app_rho} varies the coefficient $\gamma$ of the quadratic term of the surrogate objective~\eqref{eq:compact_surrogate_objective}, and the ratio $\rho:=\kappa/(2\gamma)$ between the scale $\kappa$ of the scores and $2\gamma$, on 28 training instances. Since the unconstrained minimizer of the surrogate objective is $-a/(2\gamma)$ and the scores satisfy $|a_i|\le\kappa$, the ratio $\rho$ bounds the entries of this minimizer:a small ratio leaves fewer variables of the relaxed decision at their bounds, and a large ratio pushes more of them to the bounds. Small ratios give the
best relaxed decisions and keep the QP solver converged, but leave a larger share of fractional
variables, so that the binary decision loses more with respect to the relaxed one. Large ratios
produce nearly binary relaxed decisions (small loss in the binary decision) but worse relaxed
decisions, and the QP solver frequently reaches its iteration limit because the solutions sit on
many active bounds. The two effects largely offset each other in the final gap. The deployed
decision does not depend on the QP solution (it only uses the scores), so unconverged QP solves
affect the quality of the training signal rather than the deployed decision directly.

\begin{table}[ht]
  \centering\footnotesize
  \caption{Ratio $\rho=\kappa/(2\gamma)$ and coefficient $\gamma$: fitting diagnostic on 28 training
  instances (values averaged over the last 20 epochs; binary decision obtained with the deployed
  decoding rule).}
  \label{tab:app_rho}
  \begin{tabular}{rrrrrrrr}
  \toprule
 $\gamma$ & $\rho$ & Epochs & Gap (\%) & Best (\%) & Bin.\ vs.\ rel.\ (\%) & Relaxed ($10^6$) & QP unsolved (\%) \\
  \midrule
  1.25 & 1  & 248 & 12.21 & 7.18 & 7.67 & $-11.941$ & 0.7 \\
  2.5  & 1  & 222 & 12.07 & 7.47 & 7.99 & $-12.004$ & 2.3 \\
  1.25 & 2  & 291 & 10.02 & 6.68 & 5.54 & $-11.930$ & 10.4 \\
  2.5  & 2  & 146 & 11.32 & 8.18 & 5.64 & $-11.814$ & 6.6 \\
  5    & 2  & 164 & 10.42 & 8.50 & 5.45 & $-11.884$ & 24.6 \\
  2.5  & 5  &  89 & 11.14 & 9.29 & 2.79 & $-11.509$ & 62.2 \\
  2.5  & 10 & 221 &  9.67 & 6.82 & 1.22 & $-11.424$ & 90.2 \\
  \bottomrule
  \end{tabular}
\end{table}

\subsection{Scale-aware integrality push}
\label{app:push}

The integrality push of Section~\ref{sec:losses} adds the penalty $\eta\sum_{i\in\mathcal V}x_i(1-x_i)$ on the fractionality of the relaxed decision $x=x^{\rm cont}_\theta$ to the loss, which pushes relaxed decisions towards $\{0,1\}$. With a fixed weight $\eta$, this penalty is negligible for SSOMC, whose first-stage costs are of the order of $10^5$ per variable. We therefore set the weight relative to the magnitude of the subgradient $g_\psi$ of the objective-based loss (Proposition~\ref{prop:obj-loss-gradient}),
\begin{equation}
  \eta \;=\; \lambda_{\mathrm{rel}}\,\frac{\lVert g_\psi\rVert_2}{\sqrt{n_x}},
\end{equation}
which makes $\lambda_{\mathrm{rel}}$ a relative, unit-free weight. Table~\ref{tab:app_push} shows that
a moderate weight removes most of the loss between relaxed and binary decisions while preserving
the quality of the relaxed decisions; a large weight makes the decisions binary too early and
degrades them, and can collapse training to the trivial decision.

\begin{table}[ht]
  \centering\footnotesize
  \caption{Scale-aware integrality push $\lambda_{\mathrm{rel}}$ ($\gamma$ fixed): fitting
  diagnostic on 28 training instances. $^\dagger$\, Training collapsed to the trivial decision and
  was stopped.}
  \label{tab:app_push}
  \begin{tabular}{rrrrrrrrr}
  \toprule
 $\rho$ & $\lambda_{\mathrm{rel}}$ & Epochs & Gap (\%) & Best (\%) & Bin.\ vs.\ rel.\ (\%) & Relaxed ($10^6$) & Frac. & QP unsolved (\%) \\
  \midrule
  1 & 0.3  & 243 & 6.85 & 6.10 & 2.29 & $-11.859$ & 0.017 & 0.4 \\
  1 & 0.5  & 121 & 7.73 & 5.78 & 0.81 & $-11.565$ & 0.025 & 0.0 \\
  1 & 1.0  & 7$^\dagger$ & 83.76 & 53.18 & 67.27 & $-4.069$ & 0.041 & 5.1 \\
  2 & 0    & 197 & 10.39 & 6.85 & 5.35 & $-11.888$ & 0.073 & 17.2 \\
  2 & 0.05 &  75 & 12.28 & 9.11 & 5.19 & $-11.662$ & 0.071 & 7.9 \\
  2 & 0.1  & 167 & 9.34 & 7.25 & 3.19 & $-11.741$ & 0.051 & 22.3 \\
  2 & 0.3  & 201 & 8.16 & 5.66 & 1.80 & $-11.681$ & 0.037 & 18.4 \\
  2 & 1.0  & 209 & 9.43 & 7.96 & $-0.46$ & $-11.203$ & 0.055 & 11.3 \\
  \bottomrule
  \end{tabular}
\end{table}

\subsection{Network size}
\label{app:arch}

Figure~\ref{fig:app_fit}(a) compares network widths, numbers of message-passing rounds, and MLP depths, with the best setting of Sections~\ref{app:rho}--\ref{app:push} and all other hyperparameters fixed.  Larger networks do not fit the training instances better; the best results are obtained with a moderate width.

\begin{figure}[ht]
\centering
\pgfplotstableread[col sep=comma]{appendix_ssomc/arch_windows.csv}\archtab
\pgfplotstableread[col sep=comma]{appendix_ssomc/single_curves.csv}\singtab
\begin{tikzpicture}
\begin{groupplot}[group style={group size=2 by 1, horizontal sep=1.4cm},
  width=0.52\linewidth, height=4.6cm, ymin=0, grid=major, unbounded coords=jump,
  tick label style={font=\scriptsize}, label style={font=\scriptsize}, title style={font=\footnotesize},
  legend cell align=left]
\nextgroupplot[title={(a) Network size}, xlabel={Epoch (window midpoint)}, ylabel={Gap to EF (\%)},
  legend style={font=\tiny, at={(0.5,-0.32)}, anchor=north, legend columns=4}]
  \addplot[blue, mark=*, mark size=1pt] table[x=mid, y index=1]{\archtab};
  \addplot[red, mark=square*, mark size=1pt] table[x=mid, y index=2]{\archtab};
  \addplot[black, mark=triangle*, mark size=1.2pt] table[x=mid, y index=3]{\archtab};
  \addplot[blue, dashed, mark=*, mark size=1pt] table[x=mid, y index=4]{\archtab};
  \addplot[red, dashed, mark=square*, mark size=1pt] table[x=mid, y index=5]{\archtab};
  \addplot[black, dashed, mark=triangle*, mark size=1.2pt] table[x=mid, y index=6]{\archtab};
  \addplot[orange, dotted, thick, mark=diamond*, mark size=1.2pt] table[x=mid, y index=7]{\archtab};
  \legend{128/8/2, 128/12/3, 128/16/3, 256/8/2, 256/12/3, 256/16/4, 512/12/3}
\nextgroupplot[title={(b) Single-instance fitting}, xlabel={Epoch}, ymax=30,
  legend style={font=\tiny, at={(0.5,-0.32)}, anchor=north, legend columns=2}]
  \addplot[blue, thick] table[x=epoch, y index=1]{\singtab};
  \addplot[blue, thick, dashed] table[x=epoch, y index=2]{\singtab};
  \addplot[red, thick] table[x=epoch, y index=3]{\singtab};
  \addplot[red, thick, dashed] table[x=epoch, y index=4]{\singtab};
  \addplot[black, thick] table[x=epoch, y index=5]{\singtab};
  \addplot[black, thick, dashed] table[x=epoch, y index=6]{\singtab};
  \legend{{Instance 1, $\lambda_{\mathrm{rel}}=0.1$}, {Instance 1, $\lambda_{\mathrm{rel}}=0.3$}, {Instance 2, $\lambda_{\mathrm{rel}}=0.1$}, {Instance 2, $\lambda_{\mathrm{rel}}=0.3$}, {Instance 3, $\lambda_{\mathrm{rel}}=0.1$}, {Instance 3, $\lambda_{\mathrm{rel}}=0.3$}}
\end{groupplot}
\end{tikzpicture}
\caption{Gap to the extensive form on the training instances. (a) Network size (width/message-passing rounds/MLP depth), 28 instances, averaged over windows of epochs. (b) One instance at a time.}
\label{fig:app_fit}
\end{figure}
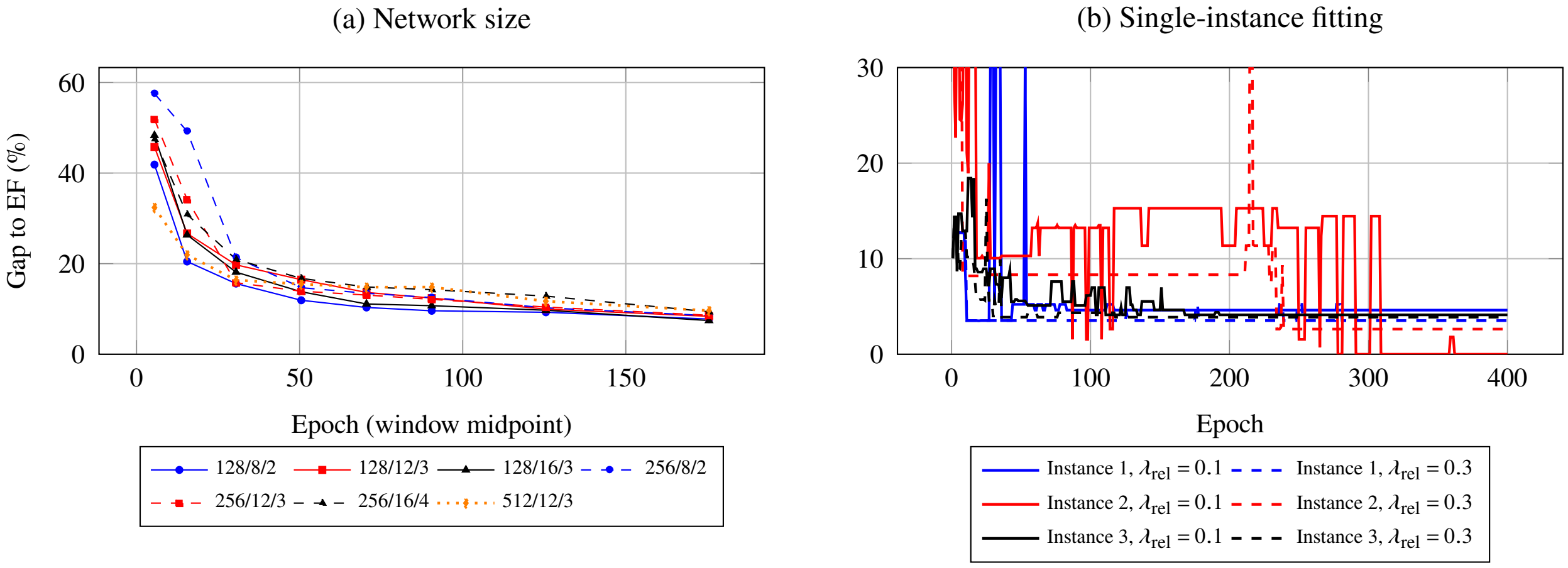

\subsection{Single-instance fitting}
\label{app:single}

Table~\ref{tab:app_single} and Figure~\ref{fig:app_fit}(b) report training on a single instance at a time. On one of the three instances, the pipeline recovers the EF optimum exactly, which illustrates our Lemma \ref{lem:recovery_strict_convex} empirically: our score-based policy can recover the optimal solution exactly. On other instances, it reaches the gap of a few percent from EF. Improvement proceeds in rare jumps after long plateaus:
once the relaxed first-stage decision is close to binary, the gradient through the surrogate program vanishes for most
variables, and progress relies on occasional changes in the decoded plan. This motivates long
training with a large patience in the full-data runs.

\begin{table}[ht]
  \centering\footnotesize
  \caption{Single-instance fitting: best gap to the extensive form, the epoch at which it was first
  reached, and the gap at the end of training.}
  \label{tab:app_single}
  \begin{tabular}{rrrrrrr}
  \toprule
 Instance & $\lambda_{\mathrm{rel}}$ & Epochs & Best gap (\%) & Reached at epoch & Final gap (\%) & Frac. \\
  \midrule
  1 & 0.1 & 400 & 3.50 &  19 & 4.62 & 0.040 \\
  1 & 0.3 & 400 & 3.53 &  11 & 3.53 & 0.000 \\
 2 & 0.1 & 400 & \textbf{0.00} & 278 & \textbf{0.00} & 0.007 \\
  2 & 0.3 & 400 & 2.63 & 234 & 2.63 & 0.000 \\
  3 & 0.1 & 400 & 4.12 & 104 & 4.12 & 0.000 \\
  3 & 0.3 & 400 & 3.88 &  30 & 3.88 & 0.000 \\
  \bottomrule
  \end{tabular}
\end{table}

\subsection{Alternative scenario encoders}
\label{app:hier}

Our graph summarizes the scenarios by four statistics per coefficient (Section~\ref{sec:graph}). On SSOMC, the harder of the two problems, we compared it with encoders whose graph contains one copy of the recourse problem per scenario. Each encoder replaced our GNN in Score-obj and was trained and selected as in Section~\ref{sec:num}: (E1) the layers of our GNN within each copy, combined in every layer by the $p_s$-weighted mean over the copies, as in the scenario encoder of Neur2SP \citep{zaheer2017deep, patel2022neur2sp}, without the statistics; (E2) the encoder of HGCN2SP \citep{wu2024hgcn2sp}, stopped after 8 to 15 epochs with a validation gap of 37--42\%, against 11--16\% for our GNN; (E3) E1 with the scenario-level graph convolutions and attention weights of HGCN2SP; and (E4) E3 with the statistics of our graph, plus four additional statistics, and a scenario similarity computed on the deviations from the scenario mean.  With our score-based policy, the only alternative encoder that improved over one we proposed is E4. However, this improvement is not statistically significant, and the network is about 75 times slower, since it processes every scenario. We, therefore, keep our graph represebtation where scenarios enter through four summary statistics: which the graph has the same size for any number of scenarios. We also evaluated E4 for Neur2SP, training only the hyperparameters of its selected model, and the improvement was again neither practically, nor statistically significant.

\begin{table}[ht]
\centering 
\footnotesize
\caption{Comparison with alternative scenario encoders on the SSOMC test instances.}
\label{tab:app_hier}
\begin{tabular}{l r rrr r}
\toprule
 & Shortfall & \multicolumn{3}{c}{Difference to statistics (ours)} & GNN \\
\cmidrule(lr){3-5}
Encoder & (\%) & Points & 95\% CI & $p$ & time (s) \\
\midrule
\multicolumn{6}{l}{\emph{Score-obj}} \\
Statistics (ours)               & 8.10  & --      & --                 & --       & 0.010 \\
E1 Mean pooling$^{a}$           & 8.97  & $+0.87$ & [$-0.48$, $+2.14$] & 0.10     & --    \\
E3 Hierarchical                 & 16.30 & $+8.20$ & [$+6.40$, $+9.98$] & $<$0.001 & 0.806 \\
E4 Hierarchical with statistics & 7.71  & $-0.39$ & [$-1.64$, $+0.76$] & 0.20     & 0.763 \\
\midrule
\multicolumn{6}{l}{\emph{Neur2SP}} \\
Statistics (ours)               & 22.59 & --      & --                 & --       & 0.025 \\
E4 Hierarchical with statistics & 25.22 & $+2.63$ & [$+0.71$, $+4.62$] & 0.66     & 1.152 \\
\bottomrule
\end{tabular}
\par\smallskip{\footnotesize Shortfall: to the reference, mean over all sizes. Difference: to the first row of the block (positive: worse), with a 95\% bootstrap interval and the Wilcoxon signed-rank $p$-value. GNN time: forward pass of the network per instance. $^{a}$Not timed; interval and $p$-value from the test run.}
\end{table}
\FloatBarrier

\end{APPENDICES}

\end{document}